\documentclass[12pt,twoside,reqno]{amsart}

\usepackage{geometry}
\usepackage{setspace}
\usepackage[dvipsnames]{xcolor} % To access colored text and hilighters

\usepackage{enumitem} % To customize numbered or itemized lists
\usepackage{comment}

\usepackage{mathtools,amssymb,amsthm,thmtools}
\usepackage{hyperref,cleveref}
\hypersetup{
    colorlinks=true,
    citecolor=Green,
    linkcolor=blue,
    filecolor=magenta,      
    urlcolor=cyan,
    pdftitle={},
    pdfpagemode=FullScreen,
}

\usepackage[backend=biber,style=alphabetic]{biblatex}
\newtheorem{thrm}{Theorem}[section]

\newtheorem{nota}[thrm]{Notation}
\newtheorem{lem}[thrm]{Lemma}
\newtheorem{cor}[thrm]{Corollary}
\newtheorem{conj}[thrm]{Conjecture}
\newtheorem{obs}[thrm]{Observation}

\newtheorem{exam}[thrm]{Example}

\newtheorem{assumption}[thrm]{Assumptions}

\newcommand{\F}{\mathbb{F}}

\newcommand{\Z}{\mathbb{Z}}

\title[A Family of Matrices Detecting WLP for $3$-Variable Monomial ACIs]{A family of matrices detecting the weak Lefschetz property for monomial almost complete intersections in three variables}
\author[Matthew D. Booth]{Matthew Davidson Booth}
\author[Adela Vraciu]{Adela Vraciu}

\address{Mathematics Department, Central Virginia Community College,
Lynchburg, VA 24502}
\email{boothm@centralvirginia.edu}
\address{Department of Mathematics, University of South Carolina, 
Columbia, SC 29208}
\email{vraciu@math.sc.edu}

\date{November 30, 2026}
\subjclass[2020]{Primary: 13E10 -- Secondary: 15A15, 13F55}
\keywords{Artinian graded algebras, determinant polynomials, level algebras, monomial almost complete intersections, weak Lefschetz property}

\begin{document}

\begin{abstract}
Consider a level monomial almost complete intersection in three variables: $\F[x,y,z]/(x^{a_{1}+t},y^{a_{2}+t},z^{a_{3}+t},x^{a_{1}}y^{a_{2}}z^{a_{3}})$ where $\operatorname{char}(\F)=0$ and $a_{1},a_{2},a_{3},t>0$. Subject to certain conditions on these exponents, the authors show in \cite{Booth-Vraciu} that the failure of the weak Lefschetz property (WLP) for this algebra when $t\geq \frac{a_{1}+a_{2}+a_{3}}{3}$ is equivalent to the vanishing of a determinant for a system of linear equations. 
For fixed values of $a_1, a_2, a_3$, we study this determinant as a function of $t$. Under certain assumptions on $a_1, a_2, a_3$, the present paper explicitly describes the matrix of this system and shows the corresponding determinant (a polynomial in $t$) is not identically zero, whence the algebra in question can fail to have WLP for at most finitely many values of $t$. In the case where $a_{3}=1$, we can say considerably more; some coefficients and roots of the determinant polynomial are calculated. We use this information to show WLP always holds for these almost complete intersections when $a_{1}<a_{2}<a_{1}+5$ and $t\geq\frac{a_{1}+a_{2}+1}{3}$.
\end{abstract}

\maketitle
\tableofcontents

\section{Introduction}

Let $\F$ be a field of characteristic zero, and consider the algebra $\F[x_{1},\ldots,x_{n}]/J$ where $J$ is an Artinian homogeneous ideal. Given a general linear form $\ell$, this algebra is said to enjoy the \emph{weak Lefschetz property (WLP)} if the multiplication by $\ell$ map, namely
\begin{equation*}
    \times \ell: \big(\F[x_{1}, \ldots, x_{n}]/J\big)_{d-1}\longrightarrow \big(\F[x_{1}, \ldots, x_{n}]/J\big)_{d},
\end{equation*}
has maximal rank at every degree $d$. The work of \cite{Stanley-80} established that the WLP (in fact the \emph{strong Lefschetz property}) holds when $J$ is a monomial complete intersection, and since then a sizable literature has been developed with the aim of deciding when other classes of algebras enjoy the WLP. The case of the monomial almost complete intersection has attracted considerable attention; in particular, level ideals in three variables have the following classification conjecture (found as 6.8 in \cite{Mig-Mir-Nag-11} and 4.13 in \cite{Cook-Nagel-21}):

\begin{conj}\label{cook-nagel-conj}
Consider the ideal $I=(x^{a_{1}+t},y^{a_{2}+t},z^{a_{3}+t},x^{a_{1}}y^{a_{2}}z^{a_{3}})\subseteq\F[x,y,z]$ where $a_{1},a_{2},a_{3},t$ satisfy the following three conditions:
\begin{equation}\label{conditions}
    0<a_{1}\leq a_{2} \leq a_{3}\leq 2(a_{1}+a_{2}),\ 3\ \text{divides}\ a_{1}+a_{2}+a_{3}, \ \text{and} \ t\geq \frac{a_{1}+a_{2}+a_{3}}{3}.
\end{equation}
If $(a_{1},a_{2},a_{3},t)$ is not $(2,9,13,9)$ or $(3,7,14,9)$, then $\F[x,y,z]/I$ fails WLP if and only if $t$ is even, $a_{1}+a_{2}+a_{3}$ is odd, and $a_{1},a_{2},a_{3}$ are not all distinct.
\end{conj}

It is known that WLP holds when any of the assumptions in \eqref{conditions} are not satisfied; we refer the reader to the introduction of \cite{Booth-Vraciu} for details. More critically, the sufficiency portion of Conjecture~\ref{cook-nagel-conj} was proven in Corollary 7.4 of \cite{Mig-Mir-Nag-11} (and later recovered in Theorem 4.10 of \cite{Cook-Nagel-21}). Though some cases have been established, the question of necessity remains open in general.

Let $(a_{1},a_{2},a_{3})$ be a triple of positive integers such that no two coordinates are equal, $3$ divides $a_{1}+a_{2}+a_{3}$, and the largest coordinate in the triple is less than twice the sum of the other two. Let $t$ be an integer satisfying $t\geq\frac{a_{1}+a_{2}+a_{3}}{3}$, and fix the level almost complete intersection $I=(x^{a_{1}+t}, y^{a_{2}+t}, z^{a_{3}+t}, x^{a_{1}}y^{a_{2}}z^{a_{3}})\subseteq\F[x,y,z]$. In \cite{Booth-Vraciu}, the authors show (Theorem 3.1) that for each parity of $t$ there exists a polynomial (in $t$) whose roots detect the failure of WLP for $\F[x,y,z]/I$. This polynomial arises as the determinant of a system of linear equations.

To briefly describe how we obtain the system, we start with a homogeneous relation
\begin{equation}\label{relation}
F(x+y+z)=Ax^{t+a_{1}}+By^{t+a_{2}}+Cz^{t+a_{3}}+Dx^{a_{1}}y^{a_{2}}z^{a_{3}}
\end{equation}
of degree $t+\frac{2(a_{1}+a_{2}+a_{3})}{3}-1$ with $F\notin I$. (The existence of such a relation is equivalent to failure of WLP for $\F[x,y,z]/I$ by Lemma 7.1 in \cite{Mig-Mir-Nag-11} and Theorem 4.10 in \cite{Cook-Nagel-21}.) Note in particular that $\deg(C)=\frac{2(a_{1}+a_{2})-a_{3}}{3}-1$. Next, we apply the homomorphism sending $z$ to $-(x+y)$ in \eqref{relation}. Letting $\tilde{f}$ denote the image of $f$ under this map, we obtain a relation in $\F[x,y]/\big(x^{t+a_{1}},y^{t+a_{2}},(x+y)^{t+a_{3}},x^{a_{1}}y^{a_{2}}(x+y)^{a_{3}}\big)$:
\begin{equation*}
    \tilde{A}x^{t+a_{1}}+\tilde{B}y^{t+a_{2}}+\tilde{C}(x+y)^{t+a_{3}}+\tilde{D}x^{a_1}y^{a_2}(x+y)^{a_3}=0.
\end{equation*}
The preceding says $\tilde{C}(x+y)^{t}+\tilde{D}x^{a_{1}}y^{a_{2}}\in (x^{t+a_{1}},y^{t+a_{2}}):(x+y)^{a_{3}}$. Let $Q_{1}$ and $Q_{2}$ denote the generators of this colon ideal. Then the aforementioned colon ideal membership can be rephrased as
\begin{equation}\label{sys-setup}
    \tilde{C}(x+y)^{t}=H_{1}Q_{1}+H_{2}Q_{2}\!\mod{(x^{a_{1}}y^{a_{2}})}.
\end{equation}
\cite{Booth-Vraciu} determines the degrees (Observation 2.5) and gives explicit formulas (Theorem 2.2) for $Q_{1}$ and $Q_{2}$. Thus, we view the coefficients of $\tilde{C}$, $H_{1}$, and $H_{2}$ as unknowns.

We get one equation for each monomial not divisible by $x^{a_{1}}y^{a_{2}}$ by setting the coefficient of that monomial on the left-hand side of \eqref{sys-setup} equal to the coefficient of the same monomial on the right-hand side. The proof of Theorem 3.1 in \cite{Booth-Vraciu} explains that this produces an $(a_{1}+a_{2})\times (a_{1}+a_{2})$ system. The entries in the corresponding matrix come from the relevant coefficients of $(x+y)^{t}$, $Q_{1}$, and $Q_{2}$, and these entries are polynomials in $t$. The determinant of this matrix is the polynomial whose vanishing detects the failure of WLP for $\F[x,y,z]/I$ whenever $t\geq\frac{a_{1}+a_{2}+a_{3}}{3}$.

Our goal in this paper is to describe this determinant polynomial for certain triples $(a_{1},a_{2},a_{3})$ and deduce information about WLP. More specifically, we work under:

\begin{assumption}\label{assume}
Let $(a_{1},a_{2},a_{3})$ be a triple of positive integers such that
\begin{enumerate}[label=(\roman*)]
    \item $a_{1}$, $a_{2}$, and $a_{3}$ are pairwise-distinct,
    \item $a_{1}+a_{2}+a_{3}\equiv 0\pmod{3}$, and
    \item $a_1+a_3\le a_2\le 2a_1-a_3$.
\end{enumerate}
\end{assumption}

Note that part (iii) of these assumptions represents a restriction on the full range of values for $a_1, a_2, a_3$ that are of interest in Conjecture~\ref{cook-nagel-conj}. (There is no loss of generality beyond this, as part (iii) is otherwise just a relabeling so that $a_2$ is the largest of $a_1, a_2, a_3$.) Most of the results in this paper concern the properties/structure of the determinant polynomial. As corollaries, we prove the following two results concerning WLP:

\begin{cor}[see \ref{fail-for-finitely-many-t}]
Under Assumptions~\ref{assume}, the algebra $\F[x,y,z]/I$ can fail WLP for at most finitely many values of $t$; in particular, $\F[x,y,z]/I$ enjoys WLP for $t\gg 0$.
\end{cor}

\begin{cor}[see \ref{no-roots-greater-than}]
When $a_{3}=1$ and $a_{2}-a_{1}\leq 3$, the algebra $\F[x,y,z]/I$ enjoys WLP for all $t\geq\frac{a_{1}+a_{2}+1}{3}$. The WLP also holds when $a_{2}-a_{1}=4$ and $t\geq\frac{a_{1}+a_{2}+1}{3}$ is even.
\end{cor}

To close the introduction, we single out three global conventions which will be in effect for the remainder of this paper. First, the field $\F$ has characteristic zero. Second, we view a general binomial coefficient $\binom{\alpha}{\beta}$ as a polynomial in $\alpha$ of degree $\beta$ provided $\beta\geq 0$; when $\beta<0$, we declare $\binom{\alpha}{\beta}=0$. Third, any empty sums are treated as evaluating to $0$ and any empty products as evaluating to $1$.

\section{Constructing the Matrix \texorpdfstring{$A^{(\varepsilon)}(t)$}{}}

Consider the algebra $\F[x,y,z]/I$ where $I:=(x^{a_1+t}, y^{a_2+t}, z^{a_3+t}, x^{a_1}y^{a_2}z^{a_3})$ is a level almost complete intersection. (Note in particular that $t\geq 1$.) We associate with $I$ the triple $(a_{1},a_{2},a_{3})$. In the context of Assumptions~\ref{assume}, we will explicitly construct and analyze the matrix described in the introduction corresponding to $(a_{1},a_{2},a_{3})$. We quote the relevant tools that we shall need:

\begin{lem}[\cite{Booth-Vraciu}, Theorem 3.1]\label{vanishing}
Assume $t\geq\frac{a_{1}+a_{2}+a_{3}}{3}$. Then WLP fails for $I$ if and only if there exists a nonzero homogeneous polynomial $C$ of degree $ \frac{2(a_{1}+a_{2})-a_{3}}{3}-1$ such that 
\begin{equation}\label{C-in-colon}
C(x+y)^t\in (x^{t+a_{1}}, y^{t+a_{2}}):(x+y)^{a_{3}}+(x^{a_{1}}y^{a_{2}}).
\end{equation}
\end{lem}

\begin{lem}[\cite{Booth-Vraciu}, Theorem 2.2]\label{colon}
Assume $a_{3}\leq a_{2}-a_{1}$. Then we have 
\begin{equation*}
    (x^{t+a_{1}}, y^{t+a_{2}}):(x+y)^{a_{3}}=(x^{t+a_{1}}, Q)
\end{equation*}
where $Q\in\F[x,y]$ is the polynomial
\begin{equation*}
    Q=y^{a_{2}-(a_{1}+a_{3})+1}\sum_{r=0}^{t+a_{1}-1}(-1)^{r}\binom{t+(a_{1}+a_{3})-2-r}{a_{3}-1}x^{t+a_{1}-1-r}y^{r},\ \, \text{of degree}\ t+a_{2}-a_{3}.
\end{equation*}
\end{lem}

Define $k:=\frac{2(a_{1}+a_{3})-a_{2}}{3}-1$. Note that $k\ge a_{3}-1$ due to the assumption~(\ref{assume}). We give an alternate description of \eqref{C-in-colon} which reduces the size of the matrix we construct.

\begin{lem}\label{equiv-cond}
Assume $k\geq a_{3}-1$. Then the condition in \eqref{C-in-colon} is equivalent to 
\begin{equation}\label{cond2}
    C(x+y)^t\in (x^{t+a_{1}}, y^{t+a_{2}}, x^{a_{1}}y^{a_{2}})+Q\mathfrak{a}
\end{equation}
where $Q$ is as defined in Lemma~\ref{colon} and $\mathfrak{a}$ is the ideal $(x^k, x^{k-1}y, \ldots, x^{k-a_{3}+1}y^{a_{3}-1})$.
\end{lem}

\begin{proof}

Assume that \eqref{C-in-colon} holds, so $C(x+y)^t=H_{1}x^{t+a_{1}}+H_{2}Q+H_{3}x^{a_{1}}y^{a_{2}}$ for some homogeneous polynomials $H_{1}, H_{2}, H_{3}$ with $\deg(H_{2})=k$. Note that  $
    (x, y)^k\subseteq \mathfrak{a}+\big((x+y)^{a_{3}}\big).$ Indeed, $\mathfrak{a}=(x, y)^k$ for $k=a_3-1$. For $k\ge a_3$,
    every monomial $x^{k-i}y^i$ with $i\ge a_3$ can be obtained as a linear combination of monomials with lower exponents on $y$ modulo $(x+y)^{a_3}$.
% To see this, if $k=a_{3}-1$, then $\mathfrak{a}=(x,y)^{k}$ trivially; otherwise $k\geq a_{3}$, so $y^{a_{3}}$ can be obtained modulo $(x+y)^{a_{3}}$ as a linear combination of monomials with lower exponents on $y$. 
Thus, $H_{2}Q$ can be written as $H_{2}'Q+\text{a multiple of}\ (x+y)^{a_{3}}Q$ with $H_{2}'\in\mathfrak{a}$, and therefore $H_{2}Q\in (x^{t+a_{1}}, y^{t+a_{2}})+Q\mathfrak{a}$, which gives \eqref{cond2}. 

For the reverse implication, note that  $$Q\mathfrak{a}\subseteq (Q)\subseteq (x^{t+a_{1}},Q)=(x^{t+a_{1}},y^{t+a_{2}}):(x+y)^{a_{3}}.$$  We conclude
\begin{equation*}
    (x^{t+a_{1}}, y^{t+a_{2}}, x^{a_{1}}y^{a_{2}})+Q\mathfrak{a}\subseteq (x^{t+a_{1}}, Q, x^{a_{1}}y^{a_{2}})=(x^{t+a_{1}}, y^{t+a_{2}}):(x+y)^{a_{3}}+(x^{a_{1}}y^{a_{2}}),
\end{equation*}
and so \eqref{cond2} implies \eqref{C-in-colon}.
\end{proof}

 The existence of a polynomial $C$ of degree $\frac{2(a_{1}+a_{2})-a_{3}}{3}-1$ that satisfies \eqref{cond2} amounts to the existence of a nontrivial solution for a system of linear equations in which the unknowns are the coefficients of $C$ and scalars $d_{0}, \ldots, d_{a_{3}-1}$. The number of unknowns is given by
\begin{equation*}
    \big(\deg(C)+1\big)+a_{3}=\frac{2(a_{1}+a_{2}+a_{3})}{3}.
\end{equation*}
We shall see momentarily that there are $\frac{2(a_{1}+a_{2}+a_{3})}{3}$ equations to match (so that our system is square). In view of Lemma~\ref{equiv-cond}, the equations are obtained by setting 
\begin{equation}\label{system}
    C(x+y)^t=\sum_{\ell=0}^{a_{3}-1}d_{\ell}x^{k-\ell}y^{\ell} Q\ \text{mod}\  (x^{t+a_{1}}, y^{t+a_{2}}, x^{a_{1}}y^{a_{2}});
\end{equation}
that is, for each monomial $x^{i}y^{j}$ of degree $t+\frac{2(a_{1}+a_{2})-a_{3}}{3}-1$ not in $(x^{t+a_{1}}, y^{t+a_{2}}, x^{a_{1}}y^{a_{2}})$, we set the coefficient of $x^{i}y^{j}$ on the left-hand side of \eqref{system} equal to the corresponding coefficient on the right-hand side. The equations correspond to monomials $x^iy^j$ where $i$ and $j$ satisfy the following four conditions:
\begin{itemize}
    \item $i+j=t+\frac{2(a_{1}+a_{2})-a_{3}}{3}-1$,
    \item $0\le i \le t+a_{1}-1$,
    \item $0\le j \le t+a_{2}-1$, and
    \item $i\le a_{1}-1$ or $j\le a_{2}-1$.
\end{itemize}

Assume $t\geq\frac{a_{1}+a_{2}+a_{3}}{3}$. There are two ranges of values for $j$, which we obtain as follows: for $0\le j \le a_{2}-1$ we have $i=t+\frac{2(a_{1}+a_{2})-a_{3}}{3}-1-j\leq t+a_{1}-1$, which is equivalent to $j\geq \frac{2a_{2}-a_{1}-a_{3}}{3}$, so the first range is
\begin{equation}\label{range1}
    \frac{2a_{2}-a_{1}-a_{3}}{3}\le j \le a_{2}-1.
\end{equation}
(The assumption $a_{2}>\max\{a_{1},a_{3}\}$ guarantees that the lower bound on this range is positive.) For $0\leq i\le a_{1}-1$, we have $j=t+\frac{2(a_{1}+a_{2})-a_{3}}{3}-1-i\geq t+\frac{2a_{2}-a_{1}-a_{3}}{3}$, so the second range is 
\begin{equation}\label{range2}
    t+\frac{2a_{2}-a_{1}-a_{3}}{3} \le j \le t+a_{2}-1.
\end{equation}
(The assumption $t\geq\frac{a_{1}+a_{2}+a_{3}}{3}$ guarantees this range is disjoint from the first range.) Now because $\frac{2a_{2}-a_{1}-a_{3}}{3}>0$, each range in \eqref{range1} and \eqref{range2} contains
\begin{equation*}
    a_{2}-\frac{2a_{2}-a_{1}-a_{3}}{3}=\frac{a_{1}+a_{2}+a_{3}}{3}\ \text{values}.
\end{equation*}
Therefore, the number of equations in our system is $\frac{2(a_{1}+a_{2}+a_{3})}{3}$ as claimed. The matrix $A(t)$ formed by this square system of $\frac{2(a_{1}+a_{2}+a_{3})}{3}$ equations and unknowns will be our primary object of interest.

Denote the ``top half'' of the matrix (i.e. the rows corresponding to the range in \eqref{range1}) by $A_1(t)$ and the ``bottom half'' (i.e. rows corresponding to \eqref{range2}) by $A_2(t)$. We will refer to the columns that correspond to the coefficients of $C$ as the ``left side'' of the matrix, while the columns that correspond to the scalars $d_{\ell}$ form the ``right side''.

Let $C = \sum_{q=0}^{\deg(C)} c_q x^{\deg(C)-q} y^q$. The entry in the row corresponding to a monomial $x^{i}y^{j}$ (for $j$ as in \eqref{range1} or \eqref{range2}) and column corresponding to the coefficient $c_q$ is $\binom{t}{j-q}$. The entry in the row corresponding to a monomial $x^{i}y^{j}$ (for $j$ as in \eqref{range1} or \eqref{range2}) and column corresponding to the scalar $d_{\ell}$ (for $0\leq \ell\leq a_{3}-1$) is found by extracting the appropriate coefficient from $Q$. From Lemma~\ref{colon}, setting the power of $x$ to $i = t+\frac{2(a_{1}+a_{2})-a_{3}}{3}-1-j$ dictates this entry is $(-1)^{t+a_1-1+k-\ell-i}\binom{i+\ell-k+a_3-1}{a_3-1}$.

\begin{nota}\label{K,L-notation}
We introduce the following bookkeeping devices:
\begin{equation*}
    K=\frac{2a_{2}-(a_{1}+a_{3})}{3}\qquad\text{and}\qquad L=\frac{a_{1}+a_{2}+a_{3}}{3}.
\end{equation*}
\end{nota}
The parameters in Notation~\ref{K,L-notation} satisfy the following relations:
\begin{equation*}
    a_{1}=2L-(K+a_{3}),\quad a_{2}=L+K,\quad \text{and}\quad k=L-K-1.
\end{equation*}
We observe that $K>0$ holds from the assumption $a_{2}>\max\{a_{1},a_{3}\}$. Further, the assumption $k\geq a_{3}-1$ implies $K+a_{3}\leq L$. On the other hand, the assumption $a_{3}\leq a_2-a_{1}$ translates to $L\leq 2K$. To summarize, we have 
\begin{equation}\label{range-of-L}
    K+a_{3}\leq L\leq 2K.
\end{equation}
% Note that the inequalities in \eqref{range-of-L} are equivalent to $a_{1}+a_{3}\leq a_{2}\leq 2a_{1}-a_{3}$; in particular, we have reduced the allowable values of $a_{2}$ down from the full range of interest for WLP, namely $\max\{a_{1},a_{3}\}<a_{2}<2(a_{1}+a_{3})$.

We now re-index the left side of our matrix. The left-side columns (coming from coefficients of $C$) are re-indexed by $c:=q+1$, so that $1\leq c\leq 2L-a_3$.
\begin{itemize}
    \item For the top part $A_1(t)$, re-index the rows by $i':=j-K+1$ (so now we have rows indexed by $1\leq i'\leq L$). The entry in position $(i',c)$ on the left side is $\binom{t}{(i'+K-1)-(c-1)} = \binom{t}{i'-c+K}$.
    \item For the bottom part $A_2(t)$, re-index the rows by $i':=j-t-K+1$ (so now we have rows indexed by $1\le i'\le L$); moreover, the row $i'$ in the bottom part $A_2(t)$ is row $i'':=L+i'$ in the entire matrix $A(t)$. Since $t$ is a nonnegative integer, the symmetry of binomial coefficients gives the entry in position $(i'',c)$ for $i''\geq L+1$:
\begin{equation*}
    \binom{t}{(i'+t+K-1)-(c-1)} = \binom{t}{i'+t+K-c}=\binom{t}{c-i'-K}=\binom{t}{c-i''+L-K}.
\end{equation*}
\end{itemize}

We now detail the entries for the right side of the matrix, consisting of the $a_3$ columns corresponding to the scalar unknowns $d_{\ell}$ for $0\leq \ell\leq a_3-1$. (The column indices run from $2L-a_{3}+1$ through $2L$.)

The entry in row $j$ and column $\ell$ is found by extracting the coefficient of $x^i$ in $x^{k-\ell}y^{\ell}Q$, where $i = t+2L-a_3-1-j$. In the summation formula for $Q$, the exponent on $x$ is $t+a_1-1-r$. Adjusting for the $x^{k-\ell}$ factor, we set $t+a_1-1-r+k-\ell=i$, which dictates that we must select the index 
\begin{equation*}
    r=t+a_1+k-1-\ell-i.
\end{equation*}
Recall that $a_1=2L-K-a_3$ and $k=L-K-1$. Substituting these and $i = t+2L-a_3-1-j$ into the upper term of the binomial coefficient from $Q$ yields
\begin{equation*}
    t+a_1+a_3-2-r = i-L+K+a_3+\ell = t+L+K-1-j+\ell.
\end{equation*}
Thus, the base formula for an entry on the right side of the matrix in row $j$ and column $\ell$ is given by
\begin{equation*}
    (-1)^{L-2K-1+j-\ell}\binom{t+L+K-1-j+\ell}{a_3-1}=(-1)^{L+j-1-\ell}\binom{t+L+K-1-j+\ell}{a_3-1}.
\end{equation*}

Now comes the re-indexing:
\begin{itemize}
    \item For the top part $A_1(t)$ where $j=i'+K-1$ for $1\leq i'\leq L$, the entry in position $(i',\ell)$ on the right side becomes
    \begin{equation*}
        (-1)^{L-K+i'-\ell}\binom{t+L-i'+\ell}{a_3-1}.
    \end{equation*}
    \item For the bottom part $A_2(t)$, we re-index the rows by $j=t+K+i'-1$ for $1\leq i'\leq L$. Recalling that this corresponds to row $i''=L+i'$ in the full matrix $A(t)$, the entry in position $(i'',\ell)$ on the right side becomes
    \begin{equation*}
        (-1)^{t+L-K+i'-\ell}\binom{L-i'+\ell}{a_3-1}=(-1)^{t-K+i''-\ell}\binom{2L-i''+\ell}{a_3-1}.
    \end{equation*}
    Notice that the binomial coefficient is independent of $t$.
\end{itemize}

To summarize these proceedings, use $j$ for a column index and set $\ell=j-(2L-a_{3}+1)$ on the right side. For $1\leq i'\leq L$, where the corresponding exponent of $y$ is $K+i'-1$, the entries of $A_{1}(t)$ are
\begin{equation*}
    (i',j)\text{-entry of }A_{1}(t)=
    \begin{cases}
        \dbinom{t}{i'-j+K} & \text{for}\ 1\leq j\leq 2L-a_{3},\\[10pt]
        (-1)^{L-K+i'-\ell}
        \dbinom{t+L-i'+\ell}{a_{3}-1} & \text{for}\ 2L-a_{3}+1\leq j\leq 2L.
    \end{cases}
\end{equation*}
For $L+1\leq i''\leq 2L$, where $i''=L+i'$ and the corresponding exponent of $y$ is $t+K+i'-1$, the entries of $A_{2}(t)$ are
\begin{equation*}
    (i'',j)\text{-entry of }A_{2}(t)=
    \begin{cases}
        \dbinom{t}{j-i''+L-K} & \text{for}\ 1\leq j\leq 2L-a_{3},\\[10pt]
        (-1)^{t-K+i''-\ell}\dbinom{2L-i''+\ell}{a_{3}-1} & \text{for}\ 2L-a_{3}+1\leq j\leq 2L.
    \end{cases}
\end{equation*}
Here and below, a row of $A_{2}(t)$ is labeled by its row index in the full matrix. The matrix $A(t)$ is the $2L\times 2L$ matrix whose first $L$ rows come from $A_{1}(t)$ and whose last $L$ rows come from $A_{2}(t)$.

We have used the coefficients of $x^{k-\ell}y^{\ell}Q$ with positive signs in the right-side columns. Thus, if $\mathbf{c}$ denotes the coefficient vector of $C$ and $\mathbf{d}=(d_{0},\ldots,d_{a_{3}-1})^{\mathsf T}$, the coefficient equations in \eqref{system} are expressed as
\begin{equation*}
    A(t)
    \begin{bmatrix}
        \mathbf{c}\\-\mathbf{d}
    \end{bmatrix}=0.
\end{equation*}

Fixing $\varepsilon\in\{0,1\}$, we define $A^{(\varepsilon)}(t)$ over $\F[t]$ by replacing $(-1)^t$ with $(-1)^{\varepsilon}$. Explicitly, the entry for column $j$ where $1\leq j\leq 2L-a_{3}$ is:
\begin{equation}\label{left-side-entries}
    \text{left side}\ (i,j)\text{-entry of}\ A^{(\varepsilon)}(t)=
    \begin{cases}
        \dbinom{t}{i-j+K} & \text{for}\ 1\leq i\leq L,\\[10pt]
        \dbinom{t}{j-i+L-K} & \text{for}\ L+1\leq i\leq 2L.
    \end{cases}
\end{equation}
For column $j=2L-a_{3}+1+\ell$ where $0\leq\ell\leq a_{3}-1$ (so $2L-a_{3}+1\leq j\leq 2L$), the entry is:
\small
\begin{equation}\label{right-side-entries}
    \text{right side}\ (i,j)\text{-entry of}\ A^{(\varepsilon)}(t)=
    \begin{cases}
        (-1)^{L-K+i-\ell}
        \dbinom{t+L-i+\ell}{a_{3}-1} & \text{for}\ 1\leq i\leq L,\\[10pt]
        (-1)^{i-K-\ell+\varepsilon}\displaystyle\binom{2L-i+\ell}{a_{3}-1} & \text{for}\ L+1\leq i\leq 2L.
    \end{cases}
\end{equation}
\normalsize
Thus, for each integer $t\geq L$ satisfying $t\equiv\varepsilon\pmod{2}$, the coefficient equations in \eqref{system} for these values of $t$ are described by
\begin{equation*}
    A^{(\varepsilon)}(t)
    \begin{bmatrix}
        \mathbf{c} \\ -\mathbf{d}
    \end{bmatrix}=0.
\end{equation*}

\begin{exam}
{\normalfont
Let $(K,L,a_{3})=(4,7,2)$, corresponding to $(a_{1},a_{2},a_{3})=(8,11,2)$. The top half of $A^{(\varepsilon)}(t)$ consists of rows $1$ through $7$, and the bottom half consists of rows $8$ through $14$. Its left side consists of columns $1$ through $12(=2L-a_{3})$, and its right side consists of columns $13$ and $14$.

Let $s=(-1)^{\varepsilon}$. We display the matrix below, omitting rows $4$ through $6$ and $11$ through $13$ for sake of space:
\begin{equation*}
    A^{(\varepsilon)}(t)=\begin{bmatrix}
        % ROW 1
        \binom{t}{4} & \binom{t}{3} & \binom{t}{2} & \binom{t}{1} & \binom{t}{0} & 0 & 0 & 0 & 0 & 0 & 0 & 0 & \binom{t+6}{1} & -\binom{t+7}{1} \\[5pt]
        % ROW 2
        \binom{t}{5} & \binom{t}{4} & \binom{t}{3} & \binom{t}{2} & \binom{t}{1} & \binom{t}{0} & 0 & 0 & 0 & 0 & 0 & 0 & -\binom{t+5}{1} & \binom{t+6}{1} \\[5pt]
        % ROW 3
        \binom{t}{6} & \binom{t}{5} & \binom{t}{4} & \binom{t}{3} & \binom{t}{2} & \binom{t}{1} & \binom{t}{0} & 0 & 0 & 0 & 0 & 0 & \binom{t+4}{1} & -\binom{t+5}{1} \\[5pt]
        % ROWS 4 THRU 6
        \vdots & \vdots & \vdots & \vdots & \vdots & \vdots & \vdots & \vdots & \vdots & \vdots & \vdots & \vdots & \vdots & \vdots \\[5pt]
        % ROW 7
        \binom{t}{10} & \binom{t}{9} & \binom{t}{8} & \binom{t}{7} & \binom{t}{6} & \binom{t}{5} & \binom{t}{4} & \binom{t}{3} & \binom{t}{2} & \binom{t}{1} & \binom{t}{0} & 0 & \binom{t}{1} & -\binom{t+1}{1} \\[10pt]
        \hline \\[-5pt]
        % ROW 8
        0 & 0 & 0 & 0 & \binom{t}{0} & \binom{t}{1} & \binom{t}{2} & \binom{t}{3} & \binom{t}{4} & \binom{t}{5} & \binom{t}{6} & \binom{t}{7} & 6s & -7s \\[5pt]
        % ROW 9
        0 & 0 & 0 & 0 & 0 & \binom{t}{0} & \binom{t}{1} & \binom{t}{2} & \binom{t}{3} & \binom{t}{4} & \binom{t}{5} & \binom{t}{6} & -5s & 6s \\[5pt]
        % ROW 10
        0 & 0 & 0 & 0 & 0 & 0 & \binom{t}{0} & \binom{t}{1} & \binom{t}{2} & \binom{t}{3} & \binom{t}{4} & \binom{t}{5} & 4s & -5s \\[5pt]
        % ROWS 11 THRU 13
        \vdots & \vdots & \vdots & \vdots & \vdots & \vdots & \vdots & \vdots & \vdots & \vdots & \vdots & \vdots & \vdots & \vdots \\[5pt]
        % ROW 14
        0 & 0 & 0 & 0 & 0 & 0 & 0 & 0 & 0 & 0 & \binom{t}{0} & \binom{t}{1} & 0 & -s
    \end{bmatrix}.
\end{equation*}
Notice that the right-side binomial coefficients in the top half depend on $t$, while the bottom half entries are independent of $t$ but involve the parity factor. One may verify (e.g. using \texttt{Macaulay2}) that the determinant of this matrix is a polynomial in $t$ of degree $43$.
}
\end{exam}

\section{Proof that \texorpdfstring{$\det\big(A^{(\varepsilon)}(t)\big)$}{} is not identically zero}

At this point, we will forget about $a_{1}$ and $a_{2}$; our attention shifts to integer triples $(K,L,a_{3})$ which satisfy the conditions
\begin{equation}\label{K,L-conditions}
    K,a_{3}\geq 1\quad \text{and}\quad K+a_{3}\leq L\leq 2K.
\end{equation}
Assuming these inequalities are satisfied, we will prove the determinant of $A^{(\varepsilon)}(t)$ (whose entries are given by \eqref{left-side-entries} and \eqref{right-side-entries}) is not identically zero by showing $\det\big(A^{(\varepsilon)}(-K)\big)\neq 0$. More precisely, our goal in this section is:

\begin{thrm}\label{detA-not-identically-zero}
Let $(K,L,a_{3})$ be a triple of integers satisfying the conditions \eqref{K,L-conditions}, and define $\delta:=L-K$. Note that $a_{3}\leq\delta\leq K$. Then for $\varepsilon\in\{0,1\}$,
\begin{equation*}
    \det\big(A^{(\varepsilon)}(-K)\big)=(-1)^{LK+L(a_{3}+1)+K+a_{3}\varepsilon}\prod_{q=0}^{\delta-a_{3}-1}\frac{q!(K+q)!}{(\delta+q)!(K-\delta+q)!}.
\end{equation*}
In particular, $\det\big(A^{(\varepsilon)}(t)\big)$ is not the zero polynomial.
\end{thrm}

In anticipation of the proof, we collect a couple of helpful tools.

\begin{obs}\label{helpful-identities}
Let $n$ be a fixed positive integer and $\alpha,\beta$ be nonnegative integers.
\begin{enumerate}[label=(\alph*)]
    \item For each $m\in\Z$, define
    \begin{equation*}
        h_{m}:=\binom{n+m-1}{m}.
    \end{equation*}
    (Recall that $h_{m}=0$ for $m<0$.) Then
    \begin{equation*}
        \sum_{q=0}^{n}(-1)^{q}\binom{n}{q}h_{m-q}=\begin{cases}
            1 & \text{if}\ m=0, \\
            0 & \text{if}\ m\neq 0,
        \end{cases}\quad \text{and}\quad \sum_{q=0}^{n}(-1)^{q}\binom{n}{q}h_{m+q}=\begin{cases}
            (-1)^{n} & \text{if}\ m=-n, \\
            0 & \text{if}\ m\neq -n.
        \end{cases}
    \end{equation*}
    \item Let $x$ be an indeterminate. Then we have
    \begin{equation*}
        \sum_{q=0}^{\alpha}(-1)^{q}\binom{\alpha}{q}\binom{x-q}{\beta}=\binom{x-\alpha}{\beta-\alpha}.
    \end{equation*}
\end{enumerate}
\end{obs}

\begin{proof}
The generating function for $h_{m}$ yields an identity:
\begin{equation*}
    \sum_{m\geq 0}h_{m}\tau^{m}=\frac{1}{(1-\tau)^{n}}\quad \implies\quad (1-\tau)^{n}\sum_{m\geq 0}h_{m}\tau^{m}=1.
\end{equation*}
We extract coefficients from the identity above. On the right-hand side, the coefficient is $1$ for $\tau^{0}$ and $0$ otherwise. On the left-hand side, the coefficient of $\tau^{m}$ is
\begin{equation*}
    \sum_{q=0}^{n}(-1)^{q}\binom{n}{q}h_{m-q}.
\end{equation*}
This proves the first summation identity in part (a).

To obtain the second summation identity, re-index the first using $p=n-q$ and then appeal to the first with $m+n$ in the role of $m$:
\begin{align*}
    \sum_{p=0}^{n}(-1)^{n-p}\binom{n}{n-p}h_{m+n-p} & =(-1)^{n}\sum_{p=0}^{n}(-1)^{p}\binom{n}{p}h_{m+n-p} \\
    & = \begin{cases}
        (-1)^{n} & \text{if}\ m+n=0, \\
        0 & \text{if}\ m+n\neq 0.
    \end{cases}
\end{align*}

The identity in part (b), for any fixed $\beta$, is easily proven by induction on $\alpha\geq 0$ with an application of Pascal's rule.
\end{proof}

The proof of Theorem~\ref{detA-not-identically-zero}, while fairly straightforward in concept, is somewhat intricate in execution due to the numerous parameters and row/column operations involved. Because of this, we include here an example which conveys the overall flow of the proof.

\begin{exam}
\normalfont
Let $(K,L,a_{3})=(5,9,2)$. Then $\delta=4$ and $K-\delta=1$, so the right-hand side of the displayed equation in Theorem~\ref{detA-not-identically-zero} reads
\begin{equation*}
    (-1)^{61+2\varepsilon}\prod_{q=0}^{1}\frac{q!(5+q)!}{(4+q)!(1+q)!}.
\end{equation*}
This product evaluates to $-15$, and we claim that
\begin{equation*}
    \det\big(A^{(\varepsilon)}(-5)\big)=-15\ \text{as well}.
\end{equation*}
In this example, $A^{(\varepsilon)}(-5)$ is an $18\times 18$ matrix, and the plan is to reduce it to the transpose of a $2\times 2$ Vandermonde matrix. (The general proof will take the starting $2L\times 2L$ matrix down to the transpose of a $(\delta-a_{3})\times (\delta-a_{3})$ Vandermonde matrix.)

Let $s=(-1)^{\varepsilon}$. Using the identity $\binom{-5}{r}=(-1)^r\binom{r+4}{r}$ for $r\geq0$ together with suitable row and column sign adjustments, we obtain the following matrix from $A^{(\varepsilon)}(-5)$:
\footnotesize
\begin{equation*}
    \begin{bmatrix}
        126&70&35&15&5&1&0&0&0&0&0&0&0&0&0&0&3&4\\
        210&126&70&35&15&5&1&0&0&0&0&0&0&0&0&0&2&3\\
        330&210&126&70&35&15&5&1&0&0&0&0&0&0&0&0&1&2\\
        495&330&210&126&70&35&15&5&1&0&0&0&0&0&0&0&0&1\\
        715&495&330&210&126&70&35&15&5&1&0&0&0&0&0&0&-1&0\\
        1001&715&495&330&210&126&70&35&15&5&1&0&0&0&0&0&-2&-1\\
        1365&1001&715&495&330&210&126&70&35&15&5&1&0&0&0&0&-3&-2\\
        1820&1365&1001&715&495&330&210&126&70&35&15&5&1&0&0&0&-4&-3\\
        2380&1820&1365&1001&715&495&330&210&126&70&35&15&5&1&0&0&-5&-4\\
        0&0&0&0&0&1&5&15&35&70&126&210&330&495&715&1001&8s&9s\\
        0&0&0&0&0&0&1&5&15&35&70&126&210&330&495&715&7s&8s\\
        0&0&0&0&0&0&0&1&5&15&35&70&126&210&330&495&6s&7s\\
        0&0&0&0&0&0&0&0&1&5&15&35&70&126&210&330&5s&6s\\
        0&0&0&0&0&0&0&0&0&1&5&15&35&70&126&210&4s&5s\\
        0&0&0&0&0&0&0&0&0&0&1&5&15&35&70&126&3s&4s\\
        0&0&0&0&0&0&0&0&0&0&0&1&5&15&35&70&2s&3s\\
        0&0&0&0&0&0&0&0&0&0&0&0&1&5&15&35&s&2s\\
        0&0&0&0&0&0&0&0&0&0&0&0&0&1&5&15&0&s
    \end{bmatrix}.
\end{equation*}
\normalsize
Call this matrix $B_{1}^{(\varepsilon)}(-5)$. It satisfies $\det\big(B_{1}^{(\varepsilon)}(-5)\big)=(-1)^{11}\det\big(A^{(\varepsilon)}(-5)\big)$.

Next, using some determinant-preserving column operations (for which we will invoke part (a) from Observation~\ref{helpful-identities}), the preceding matrix can be transformed into
\footnotesize
\begin{equation*}
    \begin{bmatrix}
        0&0&0&0&0&1&0&0&0&0&0&0&0&0&0&0&0&0\\
        0&0&0&0&0&0&1&0&0&0&0&0&0&0&0&0&0&0\\
        0&0&0&0&0&0&0&1&0&0&0&0&0&0&0&0&0&0\\
        0&0&0&0&0&0&0&0&1&0&0&0&0&0&0&0&0&0\\
        0&0&0&0&0&0&0&0&0&1&0&0&0&0&0&0&0&0\\
        0&0&0&0&0&0&0&0&0&0&1&0&0&0&0&0&0&0\\
        0&0&0&0&0&0&0&0&0&0&0&1&0&0&0&0&0&0\\
        0&0&0&0&0&0&0&0&0&0&0&0&1&0&0&0&0&0\\
        0&0&0&0&0&0&0&0&0&0&0&0&0&1&0&0&0&0\\
        -1&0&0&0&0&0&0&0&0&0&0&1365&-5005&6930&-4290&1001&8s-8&9s-9\\
        0&-1&0&0&0&0&0&0&0&0&0&1001&-3640&5005&-3080&715&7s-7&8s-8\\
        0&0&-1&0&0&0&0&0&0&0&0&715&-2574&3510&-2145&495&6s-6&7s-7\\
        0&0&0&-1&0&0&0&0&0&0&0&495&-1760&2376&-1440&330&5s-5&6s-6\\
        0&0&0&0&-1&0&0&0&0&0&0&330&-1155&1540&-924&210&4s-4&5s-5\\
        0&0&0&0&0&-1&0&0&0&0&0&210&-720&945&-560&126&3s&4s\\
        0&0&0&0&0&0&-1&0&0&0&0&126&-420&540&-315&70&2s&3s\\
        0&0&0&0&0&0&0&-1&0&0&0&70&-224&280&-160&35&s&2s\\
        0&0&0&0&0&0&0&0&-1&0&0&35&-105&126&-70&15&0&s
    \end{bmatrix}.
\end{equation*}
\normalsize
Call this matrix $B_{3}^{(\varepsilon)}(-5)$. It satisfies $\det\big(B_{3}^{(\varepsilon)}(-5)\big)=(-1)^{11}\det\big(A^{(\varepsilon)}(-5)\big)$. Notice that the right-side entries in rows $10$ through $14$ have a ``shift'' while those in rows $15$ through $18$ do not; the absence of a shift in those last rows will require some justification in the proof proper.

Our target at this moment is the bottom-right $4\times 4$ corner of $B_{3}^{(\varepsilon)}(-5)$. To get to it, we use generalized Laplace expansion along the top $9$ (in general the top $L$) rows. Thanks to the $9\times 9$ identity block, we effectively remove the first $9$ rows and columns $6$ through $14$. The sign of the determinant changes by a factor of $(-1)^{LK}=(-1)^{45}$ due to the columns involved.

In the leftover $9\times 9$ matrix, follow up with generalized Laplace expansion along the first $5$ (in general $K$) columns. Thanks to the remaining signed $5\times 5$ identity block, we effectively remove the first $5$ rows and columns to reach the bottom-right $4\times 4$ (in general $\delta\times\delta$) corner:
\begin{equation*}
    B_{5}^{(\varepsilon)}(-5):=\begin{bmatrix}
        -560&126&3s&4s\\
        -315&70&2s&3s\\
        -160&35&s&2s\\
        -70&15&0&s
    \end{bmatrix}.
\end{equation*}
Notice that $\det\big(B_{5}^{(\varepsilon)}(-5)\big)=(-1)^{11+45+5}\det\big(A^{(\varepsilon)}(-5)\big)$. It is at this point we will justify the absence of shifts in the right-side entries (with the help of part (b) in Observation~\ref{helpful-identities}).

The next move is to factor $s=(-1)^{\varepsilon}$ out of each right-side column (contributing in this case a factor of $(-1)^{2\varepsilon}$ to the determinant). Observe then that we have achieved the correct sign factor (namely $(-1)^{61+2\varepsilon}$), and we shall see that a little manipulation of $B_{5}^{(\varepsilon)}(-5)$ produces the asserted determinant value.

After factoring out $s$ from the right-side columns, a certain column operation followed by a row operation (the latter making use of part (b) from Observation~\ref{helpful-identities}) will produce a unit upper triangular $2\times 2$ (in general $a_{3}\times a_{3}$) block in the bottom right-corner of $B_{5}^{(\varepsilon)}(-5)$ and zeros in the rows above that block. Calling that block $T$, one more application of generalized Laplace expansion down the $2$ right-side columns produces
\begin{equation*}
    T=\begin{bmatrix}
        5 & 6 \\
        10 & 15
    \end{bmatrix}.
\end{equation*}
Our column selection ensures the determinant has not changed sign here.

To conclude, we multiply the second row of $T$ by $2$, divide the first column by $5$, and divide the second column by $6$. (These scalars will in general involve factorials dependent on $K$ and $\delta$.) If we call the resulting matrix $W$, then
\begin{equation*}
    W=\begin{bmatrix}
        1 & 1 \\
        4 & 5
    \end{bmatrix},\quad \text{and in particular}\quad \det(T)=15\det(W).
\end{equation*}
Now define monic polynomials $p_{1}(\tau)=1$ and $p_{2}(\tau)=\tau$, and set $X_{1}=4$ and $X_{2}=5$. Using $W^{\textsf{T}}$ to denote the transpose of $W$, notice that
\begin{equation*}
    W^{\textsf{T}}=\begin{bmatrix}
        p_{1}(X_{1}) & p_{2}(X_{1}) \\
        p_{1}(X_{2}) & p_{2}(X_{2})
    \end{bmatrix}.
\end{equation*}
The determinant of this matrix is obtained via an application of Proposition 1 from \cite{Krattenthaler-99}:
\begin{equation*}
    \det(W)=\det(W^{\textsf{T}})=\prod_{1\leq i,j\leq 2}(X_{j}-X_{i})=1.
\end{equation*}
Chaining together the pieces, we arrive at the desired conclusion:
\begin{equation*}
    \det\big(A^{(\varepsilon)}(-5)\big)=(-1)^{61+2\varepsilon}\det(T)=-15\det(W)=-15.
\end{equation*}
\end{exam}

We break the proof of Theorem~\ref{detA-not-identically-zero} into three lemmas. In preparation, let $h_{m}$ be as in part (a) of Observation~\ref{helpful-identities} with $n=K$; that is,
\begin{equation*}
    h_{m}=\binom{K+m-1}{m}\quad\text{for each}\ m\in\Z.
\end{equation*}
Observe that
\begin{equation*}
    \binom{-K}{m}=(-1)^{m}h_{m}\quad\text{for each}\ m\in\Z.
\end{equation*}
Paired with \eqref{left-side-entries}, we see that
\begin{equation*}
    \text{the left side}\ (i,j)\text{-entry of}\ A^{(\varepsilon)}(-K)=\begin{cases}
        (-1)^{i-j+K}h_{i-j+K} & \text{for}\ 1\leq i\leq L, \\
        (-1)^{j-i+L-K}h_{j-i+L-K} & \text{for}\ L+1\leq i\leq 2L.
    \end{cases}
\end{equation*}

\begin{lem}\label{steps-1-thru-6}
Define the $\delta\times \delta$ matrix $B^{(\varepsilon)}(-K)$ for $1\leq u\leq \delta$ by
\begin{equation*}
    \big[B^{(\varepsilon)}(-K)\big]_{u,v}=\begin{cases}
        \displaystyle \sum_{q=0}^{\delta-a_{3}-v}(-1)^{q}\binom{K}{q}h_{v-u+\delta+q} & \text{for}\ 1\leq v\leq \delta-a_{3}, \\[15pt]
        (-1)^{\varepsilon}\dbinom{v-u+a_{3}-1}{a_{3}-1} & \text{for}\ \delta-a_{3}+1\leq v\leq\delta.
    \end{cases}
\end{equation*}
Then we have
\begin{equation*}
    \det\big(A^{(\varepsilon)}(-K)\big)=(-1)^{LK+L(a_{3}+1)+K}\det\big(B^{(\varepsilon)}(-K)\big).
\end{equation*}
\end{lem}

\begin{proof}
This proof proceeds in six steps. First, we will perform some sign manipulation on the matrix entries. Then we shall perform a column operation on the left-side columns to obtain two identity blocks (one $L\times L$, the other $K\times K$). This is followed by using the $L\times L$ block to clear the right-side column entries in the top $L$ rows. Then we use two rounds of generalized Laplace expansion (exploiting the identity blocks) to reduce the matrix from dimensions $2L\times 2L$ down to $\delta\times\delta$. The last step will be showing that this $\delta\times \delta$ matrix is in fact $B^{(\varepsilon)}(-K)$.

\textbf{STEP 1:} We replace the matrix $A^{(\varepsilon)}(-K)$ a matrix $B_{1}^{(\varepsilon)}(-K)$ defined below, whose entries agree in absolute value with their counterparts in $A^{(\varepsilon)}(-K)$ but all left side entries are nonnegative, and right side entries are predictably signed binomial coefficients with an additional sign factor of $(-1)^{\varepsilon}$ in the bottom half of the matrix.

Define the $2L\times 2L$ matrix $B$ by $B_{i,j}=(-1)^{i+j+K}\big(A^{(\varepsilon)}(-K)\big)_{i,j}$. 
The multiplication of each entry by $(-1)^{i+j}$ does not alter the determinant, and multiplication by $(-1)^{K}$ also does not alter the determinant since the matrix is of even dimensions. Therefore $\det(B)=\det\big(A^{(\varepsilon)}(-K)\big)$. We note that the sign factor for the left side entries of $B$ is $1$ for $1\leq i\leq L$ and $(-1)^{L}$ for $L+1\leq i\leq 2L$, while the sign factor for the right side entries (in view of \eqref{right-side-entries}) is $(-1)^{L-a_{3}-1}$ for $1\leq i\leq L$ and $(-1)^{\varepsilon-a_{3}-1}$ for $L+1\leq i\leq 2L$.

To complete the sign manipulation, we multiply the bottom $L$ rows of $B$ by $(-1)^{L}$ and the rightmost $a_{3}$ columns of $B$ by $(-1)^{L+a_{3}-1}$. This takes all the sign factors to $1$ save for the bottom-right entries, which retain $(-1)^{\varepsilon}$. Call the matrix obtained this way $B_{1}^{(\varepsilon)}(-K)$. Its determinant deviates from that of $A^{(\varepsilon)}(-K)$ by a factor of $(-1)^{L^{2}+a_{3}(L+a_{3}-1)}=(-1)^{L(a_{3}+1)}$, i.e.
\begin{equation}\label{B1-det}
    \det\big(B_{1}^{(\varepsilon)}(-K)\big)=(-1)^{L(a_{3}+1)}\det\big(A^{(\varepsilon)}(-K)\big).
\end{equation}

\textbf{STEP 2:} Let $C_{j}$ stand for the $j^{\text{th}}$ column of $B_{1}^{(\varepsilon)}(-K)$. Starting from $j=1$ and going up to $j=2L-a_{3}$ (so running through the left side columns in increasing order), we perform the following column operation:
\begin{equation*}
    C_{j}\longmapsto \sum_{q=0}^{\min\{K,\, 2L-a_{3}-j\}}(-1)^{q}\binom{K}{q}C_{j+q}.
\end{equation*}
Call the matrix resulting from this series of column operations $B_{2}^{(\varepsilon)}(-K)$. Using $\mathbf{0}_{m\times n}$ to denote an $m\times n$ block of zeros, $I_{n\times n}$ to denote an $n\times n$ identity block, and $*$ for unspecified blocks (not necessarily nonzero), we claim the block structure of $B_{2}^{(\varepsilon)}(-K)$ is
\begin{equation*}
    \renewcommand{\arraystretch}{1.67}
    \left[\begin{tabular}{c|c|c|c}
        \makebox[6em]{$\mathbf{0}_{L\times K}$}
        & \makebox[6em]{$I_{L\times L}$}
        & \makebox[6em]{$\mathbf{0}_{L\times(\delta-a_3)}$}
        & \makebox[6em]{$*$} \\[5pt]
        \hline
        $(-1)^{K} I_{K\times K}$ & $*$ & $*$ & $*$ \\[5pt]
        \hline
        $\mathbf{0}_{\delta\times K}$ & $*$ & $*$ & $*$
    \end{tabular}\right].
\end{equation*}

This follows from part (a) in Observation~\ref{helpful-identities}. In more detail, we first consider the top $L$ rows and left side columns. The updated $(i,j)$-entry from the aforementioned column operation is
\begin{equation*}
    \sum_{q=0}^{\min\{K,\, 2L-a_{3}-j\}}(-1)^{q}\binom{K}{q}h_{i-j+K-q}.
\end{equation*}
We will consider this summation as being truncated if $2L-a_{3}-j<K$. When this occurs, observe every omitted term from the summation has $q\geq 2L-a_{3}-j+1$. Recall from \eqref{range-of-L} that $K+a_{3}\leq L$, and (because we are in the first $L$ rows) the row index $i\leq L$. Therefore, omitted terms from the summation have bottom binomial argument
\begin{equation*}
    i-j+K-q\leq i-j+K-(2L-a_{3}-j+1)\leq K-L+a_{3}-1<0.
\end{equation*}
The upshot is that the omitted terms vanish, so there is no harm in extending the summation to $K$ if $\min\{K,\, 2L-a_{3}-j\}=2L-a_{3}-j$. Now for $1\leq i\leq L$ and $1\leq j\leq 2L-a_{3}$, take $n=K$ and $m=i-j+K$ in the first summation identity of part (a) from Observation~\ref{helpful-identities} to see that the $(i,j)$-entry in $B_{2}^{(\varepsilon)}(-K)$ is $1$ when $j=i+K$ and is $0$ otherwise. This gives the top $L\times L$ identity block in columns $C_{K+1},\ldots,C_{K+L}$ and zeros elsewhere as claimed.

For the bottom $L$ rows and first $K$ columns, note that $1\leq j\leq K$ implies $K\leq 2L-a_{3}-j$. This means $\min\{K,\, 2L-a_{3}-j\}=K$ and so the summation for the updated $(i,j)$-entry is not truncated. Thus, for $L+1\leq i\leq 2L$ and $1\leq j\leq K$, taking $n=K$ and $m=j-i+L-K$ in the second summation identity of part (a) from Observation~\ref{helpful-identities} shows the $(i,j)$-entry in $B_{2}^{(\varepsilon)}(-K)$ is $(-1)^{K}$ when $i=L+j$ and is $0$ otherwise. This gives the bottom $K\times K$ signed identity block in rows $R_{L+1},\ldots,R_{L+K}$ and columns $C_{1},\ldots,C_{K}$ with all zeros in the $\delta\times K$ block beneath.

Notice that the column operation in this step did not alter the value of the determinant. Hence, we have
\begin{equation*}
    \det\big(B_{2}^{(\varepsilon)}(-K)\big)=\det\big(B_{1}^{(\varepsilon)}(-K)\big).
\end{equation*}

\textbf{STEP 3:} Recall $\ell=j-(2L-a_{3}+1)$ to make $0\leq \ell\leq a_{3}-1$ track how far into the right side columns we are. Taking the sign alterations from STEP 1 into account, \eqref{right-side-entries} tells us the top half right side $(i,j)$-entry of $B_{2}^{(\varepsilon)}(-K)$ is
\begin{equation*}
    \binom{\delta-i+\ell}{a_{3}-1}.
\end{equation*}
Replacing $\ell$ with $j-(2L-a_{3}+1)$, this binomial entry reads as $\binom{j-i-L-K+a_{3}-1}{a_{3}-1}$. We wish to eliminate this entry (for $1\leq i\leq L$ and $2L-a_{3}+1\leq j\leq 2L$) using the $L\times L$ identity block in columns $C_{K+1}$ through $C_{K+L}$. This prompts the following operation to be carried out on each right side column:
\begin{equation*}
    C_{j}\longmapsto C_{j}-\sum_{q=K+1}^{2L-a_{3}}\binom{j-q-L+a_{3}-1}{a_{3}-1}C_{q}.
\end{equation*}
The top index of summation being $2L-a_{3}$ causes no issue since columns with index $q$ satisfying $K+L+1\leq q\leq 2L-a_{3}$ have entry $0$ in the top $L$ rows. (We shall see shortly that this choice of top index simplifies the entries in the bottom-right corner that survive two forthcoming Laplace expansions.) Call the matrix obtained from performing this column operation $B_{3}^{(\varepsilon)}(-K)$.

By construction, the $(i,j)$-entry of $B_{3}^{(\varepsilon)}(-K)$ is $0$ for $1\leq i\leq L$ and $2L-a_{3}+1\leq j\leq 2L$ (i.e. for all top-half right-side entries). It will turn out that the only entries in the bottom-half right-side of $B_{3}^{(\varepsilon)}(-K)$ of relevance are in rows $R_{K+L+1},\ldots,R_{2L}$ (i.e. the last $\delta$ rows), so we delay an explicit description until we have isolated those entries. The main point is that the block structure of $B_{3}^{(\varepsilon)}(-K)$ is
\begin{equation*}
    \renewcommand{\arraystretch}{1.67}
    \left[\begin{tabular}{c|c|c|c}
        \makebox[6em]{$\mathbf{0}_{L\times K}$}
        & \makebox[6em]{$I_{L\times L}$}
        & \makebox[6em]{$\mathbf{0}_{L\times(\delta-a_3)}$}
        & \makebox[6em]{$\mathbf{0}_{L\times a_{3}}$} \\[5pt]
        \hline
        $(-1)^{K} I_{K\times K}$ & $*$ & $*$ & $*$ \\[5pt]
        \hline
        $\mathbf{0}_{\delta\times K}$ & $*$ & $*$ & $*$
    \end{tabular}\right].
\end{equation*}
Notice also that the column operation in this step did not alter the value of the determinant. Hence, we have
\begin{equation*}
    \det\big(B_{3}^{(\varepsilon)}(-K)\big)=\det\big(B_{2}^{(\varepsilon)}(-K)\big).
\end{equation*}

\textbf{STEP 4:} In this step and the next, we exploit the identity blocks to carry out two iterations of generalized Laplace expansion on $B_{3}^{(\varepsilon)}(-K)$.

Begin by expanding along the rows $R_{1},\ldots,R_{L}$. Among all possible choices of $L$ columns, the only choice that can contribute a nonzero term to the determinant is $C_{K+1},\ldots,C_{K+L}$ (since any other choice will have a column of all zeros in the top half). This effectively removes the top $L$ rows and columns $C_{K+1},\ldots,C_{K+L}$, leaving us with the matrix consisting of rows $R_{L+1},\ldots,R_{2L}$ (i.e. the bottom half) and columns $C_{1},\ldots,C_{K},C_{K+L+1},\ldots,C_{2L}$ (i.e. the first $K$ columns and the last $\delta$ columns). Call the $L\times L$ matrix obtained from this expansion $B_{4}^{(\varepsilon)}(-K)$, and observe that expansion along the top identity block contributes the following sign to the determinant:
\begin{equation*}
    \sum_{i=1}^{L}\big(i+(K+i)\big)\equiv LK\ (\text{mod}\ 2)\ \implies\ \det\big(B_{4}^{(\varepsilon)}(-K)\big)=(-1)^{LK}\det\big(B_{3}^{(\varepsilon)}(-K)\big).
\end{equation*}

\textbf{STEP 5:} In the $L\times L$ matrix $B_{4}^{(\varepsilon)}(-K)$, we follow up by expanding along the columns $C_{1},\ldots,C_{K}$. Among all possible choices of $K$ rows, the only choice that can contribute a nonzero term to the determinant is $R_{L+1},\ldots,R_{L+K}$ (since any other choice will have a row of all zeros in the left side). This effectively removes rows $R_{L+1},\ldots,R_{L+K}$ and columns $C_{1},\ldots,C_{K}$, leaving us with the matrix consisting of rows $R_{K+L+1},\ldots,R_{2L}$ and columns $C_{K+L+1},\ldots,C_{2L}$ (i.e. the bottom-right corner of $B_{3}^{(\varepsilon)}(-K)$.) Call the $\delta\times\delta$ matrix obtained from this expansion $B_{5}^{(\varepsilon)}(-K)$. Here the selected rows have positions $1,\ldots,K$ in $B_{4}^{(\varepsilon)}(-K)$, so the cofactor sign is $(-1)^{\sum_{j=1}^{K}(j+j)}=1$. The selected signed identity block has determinant $(-1)^{K^{2}}=(-1)^{K}$, whence
\begin{equation*}
    \det\big(B_{5}^{(\varepsilon)}(-K)\big)
    =(-1)^{K}\det\big(B_{4}^{(\varepsilon)}(-K)\big).
\end{equation*}

To collect the key pieces of information from these Laplace expansions, we reduced the $2L\times 2L$ matrix $B_{3}^{(\varepsilon)}(-K)$ down to its bottom-right corner, the $\delta\times\delta$ matrix $B_{5}^{(\varepsilon)}(-K)$. The relevant sign contribution to the determinant is
\begin{equation}\label{B5-det}
    \det\big(B_{5}^{(\varepsilon)}(-K)\big)=(-1)^{LK+K}\det\big(B_{3}^{(\varepsilon)}(-K)\big).
\end{equation}

\textbf{STEP 6:} At this time we shall prove that the right-side entries in $B_{5}^{(\varepsilon)}(-K)$ are the same as those in the rows $R_{K+L+1},\ldots,R_{2L}$ from $B_{1}^{(\varepsilon)}(-K)$. This amounts to showing that the column operation carried out in STEP 3 contributes nothing to these entries.

Fix row index $i$ with $K+L+1\leq i\leq 2L$ and column index $j$ with $2L-a_{3}+1\leq j\leq 2L$. Using \eqref{right-side-entries} and the sign adjustments of STEP 1, we see that the $(i,j)$-entry of $B_{1}^{(\varepsilon)}(-K)$ is
\begin{equation*}
    (-1)^{\varepsilon}\binom{j-i+a_{3}-1}{a_{3}-1}.
\end{equation*}
The column operation of STEP 3 subtracts from this entry
\begin{equation*}
    E_{i,j}:=\sum_{q=K+1}^{2L-a_{3}}\binom{j-q-L+a_{3}-1}{a_{3}-1}\big[B_{2}^{(\varepsilon)}(-K)\big]_{i,q}.
\end{equation*}
We would like to show $E_{i,j}=0$. The column operation in STEP 2 gives
\begin{equation*}
    \big[B_{2}^{(\varepsilon)}(-K)\big]_{i,q}=\sum_{r=0}^{\min\{K,\, 2L-a_{3}-q\}}(-1)^{r}\binom{K}{r}h_{(q+r)-i+L-K}.
\end{equation*}
Therefore,
\begin{equation*}
    E_{i,j}=\sum_{q=K+1}^{2L-a_{3}}\sum_{r=0}^{\min\{K,\, 2L-a_{3}-q\}}(-1)^{r}\binom{K}{r}\binom{j-q-L+a_{3}-1}{a_{3}-1}h_{(q+r)-i+L-K}.
\end{equation*}

Introduce here $p:=q+r$. Then for fixed $q$, the second summation when re-indexed by $p$ runs from $p=q$ to $p=\min\{K+q,2L-a_{3}\}$. With this re-indexing, interchange the order of summation in $E_{i,j}$. This means that $p$ will now run from $p=K+1$ to $p=2L-a_{3}$, and for fixed $p$ we will have $q$ run from $q=\max\{K+1,p-K\}$ to $q=p$. Finally, return the inner summation to the index $r$ (which is $p-q$). Then the lower bound $q=\max\{K+1,p-K\}$ translates to $r=\min\{p-K-1,K\}$ while the upper bound $q=p$ translates to $r=0$. The upshot of this manipulation is the realization that
\begin{equation*}
    E_{i,j}=\sum_{p=K+1}^{2L-a_{3}}\sum_{r=0}^{\min\{K,\, p-K-1\}}(-1)^{r}\binom{K}{r}\binom{j-(p-r)-L+a_{3}-1}{a_{3}-1}h_{p-i+L-K}.
\end{equation*}
Now $h_{p-i+L-K}$ is independent of $r$, so we extract this factor from the inner summation. To evaluate what remains of the inner summation, first note that we may replace the upper bound with $K$ (so that the inner sum is not truncated). Indeed, we have $h_{p-i+L-K}=0$ for $p<i-L+K$, and since $i\geq K+L+1$ implies $i-L+K\geq 2K+1$, it follows that $p-K-1\geq K$ must hold for any potential nonzero contribution. Thus,
\begin{equation*}
    E_{i,j}=\sum_{p=K+1}^{2L-a_{3}}h_{p-i+L-K}\sum_{r=0}^{K}(-1)^{r}\binom{K}{r}\binom{j-p+r-L+a_{3}-1}{a_{3}-1}.
\end{equation*}

From here, we want to apply part (b) of Observation~\ref{helpful-identities}. To do so, define $w:=K-r$ to reverse the inner summation:
\small
\begin{equation*}
    \sum_{r=0}^{K}(-1)^{r}\binom{K}{r}\binom{j-p+r-L+a_{3}-1}{a_{3}-1}=(-1)^{K}\sum_{w=0}^{K}(-1)^{w}\binom{K}{w}\binom{j-p-L+K-w+a_{3}-1}{a_{3}-1}.
\end{equation*}
\normalsize
Taking $\alpha=K$, $\beta=a_{3}-1$, and $x=j-p-L+K+a_{3}-1$ in part (b) of Observation~\ref{helpful-identities},
\begin{equation*}
    \sum_{w=0}^{K}(-1)^{w}\binom{K}{w}\binom{(j-p-L+K+a_{3}-1)-w}{a_{3}-1}=\binom{j-p-L+a_{3}-1}{a_{3}-1-K}.
\end{equation*}
All of this is to say
\begin{equation*}
    E_{i,j}=\sum_{p=K+1}^{2L-a_{3}}(-1)^{K}\binom{j-p-L+a_{3}-1}{a_{3}-1-K}h_{p-i+L-K}.
\end{equation*}
Observe that the binomial coefficient in this sum evaluates to $0$ for every $p$ because $a_{3}\leq\delta\leq K$ forces the lower argument $a_{3}-1-K<0$. This justifies the assertion that STEP 3 did not change the $(i,j)$-entry in the bottom-right corner of $B_{1}^{(\varepsilon)}(-K)$. More precisely, we have proven
\begin{equation*}
    \big[B_{5}^{(\varepsilon)}(-K)\big]_{i,j}=\big[B_{1}^{(\varepsilon)}(-K)\big]_{i,j}\quad\text{for}\ L+K+1\leq i\leq 2L\ \text{and}\ 2L-a_{3}+1\leq j\leq 2L.
\end{equation*}

Pairing \eqref{B1-det} and \eqref{B5-det} produces the sign factor from the lemma statement. To see that $B_{5}^{(\varepsilon)}(-K)$ is the same as $B^{(\varepsilon)}(-K)$ from the lemma, write $i=K+L+u$ and $j=K+L+v$ with $1\leq u,v\leq \delta$, and notice that $\delta-a_{3}-v<K$ holds for $1\leq v\leq \delta-a_{3}$. Together with the column operation carried out in STEP 2 and the work in STEP 6, for $1\leq u\leq \delta$ we have
\begin{equation*}
    \text{the}\ (u,v)\text{-entry of}\ B_{5}^{(\varepsilon)}(-K)=\begin{cases}
        \displaystyle \sum_{q=0}^{\delta-a_{3}-v}(-1)^{q}\binom{K}{q}h_{v-u+\delta+q} & \text{for}\ 1\leq v\leq \delta-a_{3}, \\[15pt]
        (-1)^{\varepsilon}\dbinom{v-u+a_{3}-1}{a_{3}-1} & \text{for}\ \delta-a_{3}+1\leq v\leq\delta.
    \end{cases}
\end{equation*}
This matrix is precisely $B^{(\varepsilon)}(-K)$. (Note that $1\leq v\leq \delta-a_{3}$ captures the remaining left-side columns, while all right-side columns are still present in the range $\delta-a_{3}+1\leq v\leq \delta$.)
\end{proof}

\begin{lem}\label{steps-7-thru-9}
Define the $(\delta-a_{3})\times (\delta-a_{3})$ matrix $T$ by
\begin{equation*}
    T:=\Bigg[\binom{K+v-1}{K+u-\delta-1}\Bigg]_{1\leq u,v\leq \delta-a_{3}}.
\end{equation*}
(If $a_{3}=\delta$, then $T$ is the empty matrix.) Then we have $\det\big(B^{(\varepsilon)}(-K)\big)=(-1)^{a_{3}\varepsilon}\det(T)$, which is to say
\begin{equation*}
    \det\big(A^{(\varepsilon)}(-K)\big)=(-1)^{LK+L(a_{3}+1)+K+a_{3}\varepsilon}\det(T).
\end{equation*}
\end{lem}

\begin{proof}
Factor $(-1)^{\varepsilon}$ from each of the right-side columns in $B^{(\varepsilon)}(-K)$, and call the matrix so obtained $B_{6}(-K)$. Its determinant satisfies
\begin{equation}\label{B6-det}
    \det\big(B_{6}(-K)\big)=(-1)^{a_{3}\varepsilon}\det\big(B^{(\varepsilon)}(-K)\big).
\end{equation}
From here, the lemma proceeds in three steps. The first step is an operation on the left-side columns to make the entries pure binomial coefficients (as opposed to the summations which currently occupy the left-side entries). The next step is a row operation to produce a unit upper triangular matrix with zeros in the block above, bringing us to the third and final step, a generalized Laplace expansion to reduce the dimensions from $\delta\times \delta$ down to $(\delta-a_{3})\times (\delta-a_{3})$. We shall continue our numbering with STEP 7 to match the index of the matrix $B$ which we have been manipulating.

\textbf{STEP 7:} The goal of this step and the next is to produce a unit upper triangular matrix in the bottom-right $a_{3}\times a_{3}$ corner of $B_{6}^{(\varepsilon)}(-K)$ with zeros in the $\delta-a_{3}$ rows above it. A column operation followed by a row operation will accomplish this task.

First, starting from $v=1$ and going up to $v=\delta-a_{3}$, perform the column operation
\begin{equation*}
    C_{v}\longmapsto \sum_{q=0}^{\delta-a_{3}-v}h_{q}C_{v+q}.
\end{equation*}
Call the matrix obtained from this column operation $B_{7}(-K)$. To describe the updated $(u,v)$-entry, we appeal to the description given in STEP 7 to see that the new entry is
\begin{equation*}
    \sum_{q=0}^{\delta-a_{3}-v}h_{q}\left(\sum_{r=0}^{\delta-a_{3}-v-q}(-1)^{r}\binom{K}{r}h_{v-u+\delta+q+r}\right).
\end{equation*}
We employ one of our tactics from STEP 6 by defining $p:=q+r$ to rewrite and interchange the preceding summations, yielding
\begin{equation*}
    \sum_{q=0}^{\delta-a_{3}-v}h_{q}\sum_{r=0}^{\delta-a_{3}-v-q}(-1)^{r}\binom{K}{r}h_{v-u+\delta+q+r}=\sum_{p=0}^{\delta-a_{3}-v}h_{v-u+\delta+p}\sum_{r=0}^{p}(-1)^{r}\binom{K}{r}h_{p-r}.
\end{equation*}
Notice that there is no harm in extending the summation over $r$ to upper bound $K$; indeed, $r>p$ forces $h_{p-r}=0$, and $p\leq\delta-a_{3}-v<K$ means this extension can never produce a nonzero contribution. With this, we may use part (a) of Observation~\ref{helpful-identities} on the inner summation to get
\begin{equation*}
    \sum_{r=0}^{K}(-1)^{r}\binom{K}{r}h_{p-r}=\begin{cases}
        1 & \text{if}\ p=0, \\
        0 & \text{otherwise},
    \end{cases}\ \implies\ \sum_{p=0}^{\delta-a_{3}-v}h_{v-u+\delta+p}\sum_{r=0}^{K}(-1)^{r}\binom{K}{r}h_{p-r}=h_{v-u+\delta}.
\end{equation*}
Recall here that $h_{v-u+\delta}=\binom{K+(v-u+\delta)-1}{v-u+\delta}$. Since $u\leq\delta$, we have $v-u+\delta\geq 1$ and therefore $\binom{K+(v-u+\delta)-1}{v-u+\delta}=\binom{K+v-u+\delta-1}{K-1}$. This means
\begin{equation*}
    \text{the}\ (u,v)\text{-entry of}\ B_{7}(-K)=\begin{cases}
        \dbinom{K+v-u+\delta-1}{K-1} & \text{for}\ 1\leq v\leq \delta-a_{3}, \\[10pt]
        \dbinom{v-u+a_{3}-1}{a_{3}-1} & \text{for}\ \delta-a_{3}+1\leq v\leq \delta.
    \end{cases}
\end{equation*}

\textbf{STEP 8:} Next, starting from $u=1$ and going up to $u=\delta$ (so working from the top row down), perform the row operation
\begin{equation*}
    R_{u}\longmapsto\sum_{q=0}^{\delta-u}(-1)^{q}\binom{\delta-u}{q}R_{u+q}.
\end{equation*}
Call the matrix obtained from this row operation $B_{8}(-K)$. The updated $(u,v)$-entry on the left side ($1\leq v\leq\delta-a_{3}$) is
\begin{equation*}
    \sum_{q=0}^{\delta-u}(-1)^{q}\binom{\delta-u}{q}\binom{K+v-u+\delta-1-q}{K-1}.
\end{equation*}
Apply part (b) of Observation~\ref{helpful-identities} with $\alpha=\delta-u$, $\beta=K-1$, and $x=K+v-u+\delta-1$ to simplify this entry to $\binom{K+v-1}{K+u-\delta-1}$. For the right side ($\delta-a_{3}+1\leq v\leq \delta$), the updated $(u,v)$-entry is
\begin{equation*}
    \sum_{q=0}^{\delta-u}(-1)^{q}\binom{\delta-u}{q}\binom{v-u+a_{3}-1-q}{a_{3}-1}.
\end{equation*}
Again, part (b) of Observation~\ref{helpful-identities} with $\alpha=\delta-u$, $\beta=a_{3}-1$, and $x=v-u+a_{3}-1$ reveals this entry is $\binom{v-\delta+a_{3}-1}{u-\delta+a_{3}-1}$.

In summary, for $1\leq u\leq \delta-a_{3}$ we have
\begin{equation*}
    \text{the}\ (u,v)\text{-entry of}\ B_{8}(-K)=\begin{cases}
        \dbinom{K+v-1}{K+u-\delta-1} & \text{for}\ 1\leq v\leq \delta-a_{3}, \\[10pt]
        \dbinom{v-\delta+a_{3}-1}{u-\delta+a_{3}-1} & \text{for}\ \delta-a_{3}+1\leq v\leq \delta.
    \end{cases}
\end{equation*}
In particular, the right-side entries are $0$ in rows $R_{1},\ldots, R_{\delta-a_{3}}$ because the lower argument of $\binom{v-\delta+a_{3}-1}{u-\delta+a_{3}-1}$ is negative for $u$ in this range. Moreover, for $u\geq \delta-a_{3}+1$, the right-side entry in row $R_{u}$ and column $C_{v}$ is $1$ when $u=v$ and $0$ when $u>v$. Thus, letting $U_{n\times n}$ stand for a unit upper triangular $n\times n$ matrix, the block structure of $B_{8}(-K)$ is given by
\begin{equation*}
    \renewcommand{\arraystretch}{1.67}
    \left[\begin{tabular}{c|c}
        \makebox[4em]{$T$}
        & \makebox[5em]{$\mathbf{0}_{(\delta-a_{3})\times a_{3}}$} \\[5pt]
        \hline
        $*$ & $U_{a_{3}\times a_{3}}$
    \end{tabular}\right]\quad \text{where}\quad T:=\Bigg[\binom{K+v-1}{K+u-\delta-1}\Bigg]_{1\leq u,v\leq \delta-a_{3}}.
\end{equation*}
Notice also that neither the column operation nor the row operation altered the determinant, so we have
\begin{equation*}
    \det\big(B_{8}(-K)\big)=\det\big(B_{7}(-K)\big)=\det\big(B_{6}(-K)\big).
\end{equation*}

\textbf{STEP 9:} It is time for one more generalized Laplace expansion, this time down the last $a_{3}$ columns of $B_{8}(-K)$, namely $C_{\delta-a_{3}+1},\ldots,C_{\delta}$. In view of the rows of zeros above $U_{a_{3}\times a_{3}}$, the only choice of $a_{3}$ rows that could contribute a nonzero term to the determinant is $R_{\delta-a_{3}+1},\ldots,R_{\delta}$. This effectively removes the bottom $a_{3}$ rows and rightmost $a_{3}$ columns, leaving us with the $(\delta-a_{3})\times (\delta-a_{3})$ matrix $T$. Note that $\det(U_{a_{3}\times a_{3}})=1$, and expansion down these columns contributes no sign factor:
\begin{equation*}
    \sum_{q=\delta-a_{3}+1}^{\delta}(q+q)\equiv 0\ (\text{mod}\ 2)\quad\implies\quad \det(T)=\det\big(B_{8}(-K)\big).
\end{equation*}

We have established that $\det(T)=(-1)^{a_{3}\varepsilon}\det\big(B^{(\varepsilon)}(-K)\big)$ in light of \eqref{B6-det}. Hence, from Lemma~\ref{steps-1-thru-6} we conclude
\begin{equation*}
    \det\big(A^{(\varepsilon)}(-K)\big)=(-1)^{LK+L(a_{3}+1)+K+a_{3}\varepsilon}\det(T).
\end{equation*}
\end{proof}

\begin{lem}\label{steps-10-&-11}
For $T$ as defined in Lemma~\ref{steps-7-thru-9}, we have
\begin{equation*}
    \det(T)=\prod_{q=0}^{\delta-a_{3}-1}\frac{q!(K+q)!}{(\delta+q)!(K-\delta+q)!}.
\end{equation*}
\end{lem}

\begin{proof}
Recall first that if $a_{3}=\delta$, then $T$ is empty and by convention has determinant $1$. The product from the lemma statement is also empty in this case, so we assume for the remainder of the proof that $a_{3}<\delta$ holds.

We scale each row and column of $T$ according to
\begin{equation*}
    R_{u}\longmapsto (K+u-\delta-1)!\cdot R_{u}\qquad\text{and}\qquad C_{v}\longmapsto\frac{(v+\delta-1)!}{(v+K-1)!}\cdot C_{v}.
\end{equation*}
Call the matrix obtained from these scalings $W$. The $(u,v)$-entry of $T$ is $\frac{(v+K-1)!}{(K+u-\delta-1)!(v-u+\delta)!}$, so the effect of the scalings gives
\begin{equation*}
    W=\Bigg[\frac{(v+\delta-1)!}{(v+\delta-u)!}\Bigg]_{1\leq u,v\leq \delta-a_{3}}=\Bigg[\prod_{q=0}^{u-2}(v+\delta-1-q)\Bigg]_{1\leq u,v\leq \delta-a_{3}}.
\end{equation*}
The effect on the determinant is
\begin{equation*}
    \det(W)=\left(\prod_{q=1}^{\delta-a_{3}}\frac{(K+q-\delta-1)!(q+\delta-1)!}{(q+K-1)!}\right)\det(T).
\end{equation*}
Shifting the index down $1$ and solving for $\det(T)$ yields
\begin{equation}\label{T-det}
    \det(T)=\left(\prod_{q=0}^{\delta-a_{3}-1}\frac{(K+q)!}{(\delta+q)!(K-\delta+q)!}\right)\det(W).
\end{equation}

To evaluate $\det(W)$, define the polynomial
\begin{equation*}
    p_{v}(\tau):=\prod_{q=0}^{v-2}(\tau-q)\quad \text{for each}\ 1\leq v\leq \delta-a_{3}.
\end{equation*}
Notice $p_{v}(\tau)$ is monic of degree $v-1$. Now define $X_{u}:=u+\delta-1$ for each $1\leq u\leq \delta-a_{3}$ and observe that
\begin{equation*}
    W=\Bigg[\prod_{q=0}^{u-2}(v+\delta-1-q)\Bigg]_{1\leq u,v\leq \delta-a_{3}}\quad \implies\quad W^{\textsf{T}}=\Big[\ p_{v}(X_{u})\ \Big]_{1\leq u,v\leq \delta-a_{3}}
\end{equation*}
where $W^{\textsf{T}}$ denotes the transpose of $W$. Applying Proposition 1 of \cite{Krattenthaler-99},
\begin{equation}\label{W-det}
    \det(W)=\det(W^{\textsf{T}})=\prod_{1\leq u<v\leq \delta-a_{3}}(X_{v}-X_{u})=\prod_{1\leq u<v\leq \delta-a_{3}}(v-u)=\prod_{q=0}^{\delta-a_{3}-1}q!,
\end{equation}
so pairing \eqref{T-det} with \eqref{W-det} proves the lemma.
\end{proof}

\begin{proof}[Proof of Theorem~\ref{detA-not-identically-zero}]
This is immediate from Lemmas~\ref{steps-7-thru-9} and \ref{steps-10-&-11}. Indeed,
\begin{align*}
    \det\big(A^{(\varepsilon)}(-K)\big) & =(-1)^{LK+L(a_{3}+1)+K+a_{3}\varepsilon}\det(T) \\
    & =(-1)^{LK+L(a_{3}+1)+K+a_{3}\varepsilon}\prod_{q=0}^{\delta-a_{3}-1}\frac{q!(K+q)!}{(\delta+q)!(K-\delta+q)!}.
\end{align*}
This quantity is obviously nonzero.
\end{proof}

Along with Theorem~\ref{detA-not-identically-zero}, the following would supply a rough upper bound on the number of $t$-values for which $\det\big(A^{(\varepsilon)}(t)\big)=0$; Corollary~\ref{deg-conj-true-for-a_3=1} will show it is true when $a_{3}=1$.

\begin{conj}\label{degree-conj}
Let $(K,L,a_{3})$ be a triple of integers satisfying the conditions in \eqref{K,L-conditions}, and set $\delta=L-K$. Then the degree of $\det\big(A^{(\varepsilon)}(t)\big)$ is $L^{2}-a_{3}\delta+\max\{0,\delta-K+2a_{3}-3\}$.
\end{conj}

Interestingly, our experiments suggest this conjecture still gives the correct degree of $\det\big(A^{(\varepsilon)}(t)\big)$ even when the condition $L\leq 2K$ is dropped, but allowing these larger values of $L$ does not translate to any additional results about WLP under our hypotheses. 

To conclude this section, we specialize by returning to the choice
\begin{equation*}
    K=\frac{2a_{2}-(a_{1}+a_{3})}{3}\quad\text{and}\quad L=\frac{a_{1}+a_{2}+a_{3}}{3},\quad \text{as in Notation~\ref{K,L-notation}},
\end{equation*}
where Assumptions~\ref{assume} are in effect. 

\begin{cor}\label{fail-for-finitely-many-t}
Under Assumptions~\ref{assume}, the algebra $\F[x,y,z]/I$ where $I$ is the almost complete intersection $(x^{a_{1}+t},y^{a_{2}+t},z^{a_{3}+t},x^{a_{1}}y^{a_{2}}z^{a_{3}})$ fails to have the weak Lefschetz property for at most finitely many values of $t\geq\frac{a_{1}+a_{2}+a_{3}}{3}$. In particular, WLP holds for $t \gg 0$.
\end{cor}

\begin{proof}
Set $K=\frac{2a_{2}-(a_{1}+a_{3})}{3}$ and $L=\frac{a_{1}+a_{2}+a_{3}}{3}$. Then $\F[x,y,z]/I$ fails WLP if and only if $\det\big(A^{(\varepsilon)}(t)\big)=0$ by Lemma~\ref{vanishing} and the construction of $A^{(\varepsilon)}(t)$ from \eqref{system}. Since the determinant polynomial is not identically zero by Theorem~\ref{detA-not-identically-zero}, the corollary follows.
\end{proof}

\section{The First Two Coefficients of \texorpdfstring{$\det\big(A^{(\varepsilon)}(t)\big)$}{} when \texorpdfstring{$a_{3}=1$}{}}

From this point forward, we assume $(a_{1},a_{2},a_{3})=(a,a+b,1)$ where $a\geq 2$ and $b\geq 1$. Then Notation~\ref{K,L-notation} and \eqref{K,L-conditions} give
\begin{equation}\label{a3=1-conditions}
    K=\frac{a+2b-1}{3},\quad L=\frac{2a+b+1}{3},\quad \text{and the range}\quad K+1\leq L\leq 2K.
\end{equation}
For later reference, we record from these choices that $a=2L-K-1$ and $b=2K-L+1$.

The matrix for $A^{(\varepsilon)}(t)$ has only a single right-side column when $a_{3}=1$. The left-side columns (of which there are $2L-1$) have entries exactly as described in \eqref{left-side-entries}, and the single right-side column is described by setting $a_{3}=1$ in \eqref{right-side-entries}. Explicitly,
\begin{equation*}
    \text{the}\ (i,2L)\text{-entry of}\ A^{(\varepsilon)}(t)=
    \begin{cases}
        (-1)^{L-K+i} & \text{for}\ 1\leq i\leq L,\\[4pt]
        (-1)^{i-K+\varepsilon} & \text{for}\ L+1\leq i\leq2L
    \end{cases}\quad \text{when}\ a_{3}=1.
\end{equation*}
We will determine the degree and leading two coefficients of $\det\big(A^{(\varepsilon)}(t)\big)$. In anticipation of the proofs to come, we have a lemma calculating the determinant of a certain matrix.

\begin{lem}\label{special-det-evals}
Fix any positive integer $n$ and any nonnegative integer $s$. Further, let $x$ be an indeterminate. If
\begin{equation*}
    G=\bigg[\binom{x}{i-j+s}\bigg]_{1\leq i,j\leq n},\quad\text{then}\ \det(G)=\prod_{q=0}^{n-1}\frac{q!(x+q)!}{(q+s)!(x+q-s)!}
\end{equation*}
where $\frac{(x+q)!}{(x+q-s)!}$ is interpreted as the product $(x+q)(x+q-1)\cdots(x+q-s+1)$ for $s\geq 1$. (When $s=0$, this product is empty and so is treated as $1$.)
\end{lem}

\begin{proof}
We appeal to the identity contained in (2.17) of \cite{Krattenthaler-99} with $a=s$ and $b=x-s$ to obtain the formal product
\begin{align}\label{transpose}
    \det\bigg[\binom{x}{s-i+j}\bigg]_{1\leq i,j\leq n} & =\prod_{i=1}^{n}\prod_{j=1}^{s}\prod_{k=1}^{x-s}\frac{i+j+k-1}{i+j+k-2} \\
    & =\prod_{i=1}^{n}\prod_{j=1}^{s}\frac{i+j+x-s-1}{i+j-1} \nonumber \\
    & =\prod_{i=1}^{n}\frac{(i-1)!(x+i-1)!}{(i-1+s)!(x+i-1-s)!}. \nonumber
\end{align}
 This identity is valid if $x$ is any integer greater than or equal to $s$, hence true as a polynomial identity. Note that the matrix in \eqref{transpose} is the transpose of $G$, thus it has the same determinant. Re-indexing the last line by setting $q=i-1$ completes the proof.
\end{proof}

Now we state the main theorem.

\begin{thrm}\label{lead-coeffs}
Let $K$ and $L$ be positive integers satisfying $K+1\leq L\leq 2K$. We define
\begin{equation*}
    \delta=L-K,\quad \Lambda_{1}=\prod_{q=0}^{L-1}\frac{q!}{(q+K)!},\quad \text{and}\quad \Lambda_{2}=\prod_{q=0}^{L-2}\frac{q!}{(q+\delta)!}.
\end{equation*}
Then
\begin{enumerate}
    \item[(i)] The degree of $\det\big(A^{(\varepsilon)}(t)\big)$ is $L^{2}-\delta$, and the leading coefficient is $(-1)^{K+\varepsilon}\Lambda_{1}\Lambda_{2}$.
    \item[(ii)] If $L<2K$, then the coefficient of $t^{L^{2}-\delta-1}$ in $\det\big(A^{(\varepsilon)}(t)\big)$ is
    \begin{equation*}
        (-1)^{K+\varepsilon}\Lambda_{1}\Lambda_{2}\cdot\dfrac{1}{2}\delta(2LK+\delta-1).
    \end{equation*}
\end{enumerate}
\end{thrm}

We will prove this theorem through a series of steps, our strategy being outlined as follows: we first perform some row operations and cofactor expansion to realize $\det\big(A^{(\varepsilon)}(t)\big)$ as a sum of two determinants $\det(M_{T})$ and $\det(M_{B})$, see \eqref{det-as-sum}. Then we will provide a lemma for each of $\det(M_{T})$ and $\det(M_{B})$ computing their degrees and relevant coefficients, from which the theorem will follow quickly.

Let $R_{i}$ denote the $i^{\text{th}}$ row and $C_{j}$ denote the $j^{\text{th}}$ column of $A^{(\varepsilon)}(t)$. We perform the following row operations (which preserve the determinant):
\begin{itemize}
    \item fix $R_{1}$ and $R_{2L}$ (i.e. the first and last rows);
    \item starting at $i=L$ and going down to $i=2$, carry out $R_{i}\longmapsto R_{i}+R_{i-1}$;
    \item starting at $i=L+1$ and going up to $i=2L-1$, carry out $R_{i}\longmapsto R_{i}+R_{i+1}$.
\end{itemize}
The entries in $R_{1}$ are unchanged. For $2\leq i\leq L$, the updated entry in the top half of $A^{(\varepsilon)}(t)$ is given by:
\begin{equation*}
    (R_{i},C_{j})\text{-entry}=\begin{cases}
        \dbinom{t+1}{i-j+K} & \text{if}\ 1\leq j\leq 2L-1, \\[3pt]
        0 & \text{if}\ j=2L.
    \end{cases}
\end{equation*}
In a similar way, the entries in $R_{2L}$ are unchanged, and for $L+1\leq i\leq 2L-1$ the updated entry in the bottom half of $A^{(\varepsilon)}(t)$ is given by
\begin{equation*}
    (R_{i},C_{j})\text{-entry}=\begin{cases}
        \dbinom{t+1}{j-i+L-K} & \text{if}\ 1\leq j\leq 2L-1, \\
        0 & \text{if}\ j=2L.
    \end{cases}
\end{equation*}
Observe that $C_{2L}$ now has exactly two nonzero entries:$(-1)^{L-K+1}$ in row $R_{1}$ and $(-1)^{2L-K+\varepsilon}$ in row $R_{2L}$. We will expand the determinant down this column. Let $M_{B}$ and $M_{T}$ denote the $(2L-1)\times (2L-1)$ matrices obtained from the updated $A^{(\varepsilon)}(t)$ by deleting $(\text{row}\ R_{1},\, \text{column}\ C_{2L})$ and $(\text{row}\ R_{2L},\, \text{column}\ C_{2L})$, respectively. (In this way, $M_{T}$ retains all the top rows of $A^{(\varepsilon)}(t)$ and $M_{B}$ retains all the bottom rows.) The first cofactor sign is $(-1)^{1+2L}=-1$ and the second is $(-1)^{2L+2L}=1$, so recalling $L-K=\delta$ yields
\begin{equation}\label{det-as-sum}
    \det\big(A^{(\varepsilon)}(t)\big)=(-1)^{\delta}\det(M_{B})+(-1)^{K+\varepsilon}\det(M_{T}).
\end{equation}

We now analyze each of $M_{T}$ and $M_{B}$ separately. We shall refer to $\Lambda_{1}$ and $\Lambda_{2}$ from the statement of Theorem~\ref{lead-coeffs} in both of the following lemmas.

\begin{lem}\label{top-block}
For $M_{T}$ as defined above, we have
\begin{equation*}
    \det(M_{T})=\Lambda_{1}\Lambda_{2}\left(t^{L^{2}-\delta}+\frac{1}{2}\delta(2LK+\delta-1)t^{L^{2}-\delta-1}+\text{lower-degree terms}\right).
\end{equation*}
In particular, $\deg\big(\det(M_{T})\big)=L^{2}-\delta$.
\end{lem}

\begin{proof}
We use the Leibniz formula for calculating the determinant as a sum of products of entries over all permutations of column indices. We will identify the permutations which maximize the $t$-degree of the resulting products. 
Let $U=\{1,2,\ldots,2L-1\}$, and let $S\subseteq U$ represent a selection of $L$ columns assigned to the top $L$ rows. Then $U\setminus S$ is the assignment of the remaining columns to the bottom $L-1$ rows. For a fixed choice of $S$, every nonzero determinant term using exactly the columns in $S$ for the top rows has the same $t$-degree, since the degree contribution depends only on the sum of the chosen column indices. More precisely, whenever the entry $(R_{i},C_{j})$ is nonzero, its $t$-degree is $i-j+K$. Hence the total degree contribution from the top rows is
\begin{equation*}
    \sum_{i=1}^{L}(i+K)-\sum_{j\in S}j.
\end{equation*}
Likewise,whenever the entry $(R_{L+i},C_{j})$ is nonzero, its $t$-degree is $j-i-K$ (for $1\leq i\leq L-1$), so the total $t$-degree contribution from the bottom rows is
\begin{align*}
    \sum_{j\in U\setminus S}j-\sum_{i=1}^{L-1}(i+K) & =\left(\sum_{j=1}^{2L-1}j-\sum_{j\in S}j\right)-\sum_{i=1}^{L-1}(i+K) \\
    & =L(2L-1)-\sum_{i=1}^{L-1}(i+K)-\sum_{j\in S}j.
\end{align*}
It follows that a nonzero determinant term (in the Leibniz formula) arising from the column selection corresponding to $S$ has $t$-degree
\begin{align*}
    \left[\sum_{i=1}^{L}(i+K)-\sum_{j\in S}j\right] & +\left[L(2L-1)-\sum_{i=1}^{L-1}(i+K)-\sum_{j\in S}j\right]=
    2L^{2}+K-2\sum_{j\in S}j.
\end{align*}
To maximize this value, we should choose the $L$ smallest members of $U$ to make up $S$. The unique choice of $S\subseteq U$ which maximizes the $t$-degree is $S=\{1,2,\ldots,L\}$. Therefore, every term in $\det(M_{T})$ has $t$-degree at most
\begin{align*}
    2L^{2}+K-2\sum_{j\in S}j & \leq 2L^{2}+K-2\left(\frac{L(L+1)}{2}\right)  =L^{2}+K-L 
     =L^{2}-\delta,
\end{align*}
and this maximum degree is achieved only when $S=\{1,\ldots, L\}$. Moreover, any other choice of $S$ will lower the degree by a multiple of $2$, so $S=\{1,\ldots, L\}$ also suffices to describe the contribution of $M_{T}$ to the degree $L^{2}-\delta-1$ term.

Now we wish to determine the coefficients of $t^{L^{2}-\delta}$ and $t^{L^{2}-\delta-1}$ in $\det(M_{T})$. Let
\begin{equation*}
    P_{T}=\bigg[\binom{t}{i-j+K}\bigg]_{1\leq i,j\leq L}\quad\text{and}\quad Q_{T}=\bigg[\binom{t+1}{j-i+L-K}\bigg]_{L+1\leq i,j\leq 2L-1}.
\end{equation*}
These are related to $M_{T}$ as follows. First, let $H$ denote the $L\times L$ block of $M_{T}$ obtained by restricting to rows $R_{1},\ldots,R_{L}$ and columns $C_{1},\ldots,C_{L}$. Then $H$ is transformed into $P_{T}$ by the determinant-preserving row operation $R_{i}\mapsto R_{i}-R_{i-1}$ performed in increasing order for $2\leq i\leq L$. Thus $\det(H)=\det(P_{T})$, while $Q_{T}$ is the $(L-1)\times (L-1)$ submatrix obtained from $M_{T}$ by restricting to rows $R_{L+1}$ through $R_{2L-1}$ and columns $C_{L+1}$ through $C_{2L-1}$.

The degree analysis indicates that every column split other than $S=\{1,\ldots,L\}$ contributes only terms of degree at most $L^2-\delta-2$ to $\det(M_{T})$. Further, the cofactor expansion corresponding to $S=\{1,\ldots,L\}$ has sign contribution $(-1)^{2(1+\cdots+L)}=1$. Hence, we have
\begin{align}\label{MT-as-product}
    \det(M_T) & =\det(H)\det(Q_{T})+\text{terms of degree at most}\ L^2-\delta-2 \nonumber \\
    & =\det(P_{T})\det(Q_{T})+\text{terms of degree at most}\ L^2-\delta-2.
\end{align}
We evaluate $\det(P_{T})$ by applying Lemma~\ref{special-det-evals} with $n=L$, $s=K$, and $x=t$:
\begin{align*}
    \det(P_{T}) & = \prod_{q=0}^{L-1}\frac{q!(t+q)!}{(q+K)!(t+q-K)!} \\
    & =\prod_{q=0}^{L-1}\frac{q!}{(q+K)!}\cdot\prod_{q=0}^{L-1}\big((t+q)(t+q-1)\cdots(t+q-K+1)\big)=\Lambda_{1}\prod_{q=0}^{L-1}\prod_{r=0}^{K-1}(t+q-r).
\end{align*}
This shows $\deg\big(\det(P_{T})\big)=LK$, and the coefficient of $t^{LK}$ is $\Lambda_{1}$. The coefficient of $t^{LK-1}$ in $\displaystyle \prod_{q=0}^{L-1}\prod_{r=0}^{K-1}(t+q-r)$ is the sum of the constant terms in the  linear factors: 
\begin{equation*}
    \sum_{q=0}^{L-1}\sum_{r=0}^{K-1}(q-r)=K\cdot\frac{L(L-1)}{2}-L\cdot\frac{K(K-1)}{2}=\frac{1}{2}LK(L-K)=\frac{1}{2}LK\delta.
\end{equation*}
This leads to the following expression for $\det(P_{T})$:
\begin{equation*}
    \det(P_{T})=\Lambda_{1}\left(t^{LK}+\frac{1}{2}LK\delta\cdot t^{LK-1}+\text{lower-degree terms}\right).
\end{equation*}
The matrix $Q_{T}$ is not in a form amenable to Lemma~\ref{special-det-evals}, but its transpose is (after shifting the $i$ and $j$ index ranges down by $L$ and taking $n=L-1$, $s=\delta$, and $x=t+1$). An argument similar to that given for $P_{T}$ reveals
\begin{align*}
    \det(Q_{T}) & =\Lambda_{2}\prod_{q=0}^{L-2}\prod_{r=0}^{\delta-1}(t+1+q-r) \\
    & =\Lambda_{2}\left(t^{\delta(L-1)}+\frac{1}{2}\delta(L-1)(K+1)t^{\delta(L-1)-1}+\text{lower-degree terms}\right).
\end{align*}
(The coefficient of $t^{\delta(L-1)-1}$ is obtained as $\sum_{q}\sum_{r}(1+q-r)$.) Note that $LK+\delta(L-1)=L^{2}-\delta$, and thus $\deg\big(\det(P_{T})\det(Q_{T})\big)=L^{2}-\delta$. Furthermore, the polynomial expressions obtained for $\det(P_{T})$ and $\det(Q_{T})$ imply
\begin{equation*}
    \Lambda_{1}\Lambda_{2}\ \text{is the coefficient of}\ t^{L^{2}-\delta}\ \text{in}\ \det(P_{T})\det(Q_{T}),\quad\text{and}
\end{equation*}
\begin{equation*}
    \Lambda_{1}\Lambda_{2}\left(\frac{1}{2}\delta (L-1)(K+1)+\frac{1}{2}LK\delta\right)\ \text{is the coefficient of}\ t^{L^{2}-\delta-1}\ \text{in}\ \det(P_{T})\det(Q_{T}).
\end{equation*}
In light of \eqref{MT-as-product}, the result of the lemma follows after noting
\begin{equation*}
    (L-1)(K+1)+LK=2LK+\delta-1.
\end{equation*}
\end{proof}

\begin{lem}\label{bottom-block}
For $M_{B}$ as defined in \eqref{det-as-sum}, we have $\deg\big(\det(M_{B})\big)\le L^{2}-K-1$.
\end{lem}

\begin{proof}
The argument is entirely analogous to that given for $M_{T}$. Let $U=\{1,2,\ldots,2L-1\}$, and let $S$ be a selection of $L-1$ columns assigned to the top $L-1$ rows. The total degree of a nonzero determinant term corresponding to $S$ is
\begin{equation*}
    \underbrace{\left[\sum_{i=2}^{L}(i+K)-\sum_{j\in S}j\right]}_{\text{contribution from rows}\ R_{2},\ldots,R_{L}}+\underbrace{\left[\sum_{j\in U\setminus S}j-\sum_{i=1}^{L}(K+i)\right]}_{\text{contribution from rows}\ R_{L+1},\ldots,R_{2L}}.
\end{equation*}
Simplifying the above expression shows the degree is at most
\begin{align*}
    2L^{2}-L-K-1-2\sum_{j\in S}j & \leq 2L^{2}-L-K-1-2\left(\frac{L(L-1)}{2}\right) \\
    & = L^{2}-K-1.
\end{align*}
\end{proof}

With these tools in hand, the proof of the main theorem proceeds in short order.

\begin{proof}[Proof of Theorem~\ref{lead-coeffs}]
Comparing the degrees of $\det(M_{T})$ and $\det(M_{B})$ from Lemmas~\ref{top-block} and \ref{bottom-block}, respectively, we see that
\begin{equation*}
    \deg\big(\det(M_{T})\big)-\deg\big(\det(M_{B})\big)\geq (L^{2}-\delta)-(L^{2}-K-1)=K-\delta+1.
\end{equation*}
Since $\delta\leq K$, we have
\begin{equation*}
    \deg\big(\det(M_{T})\big)\geq\deg\big(\det(M_{B})\big)+1
\end{equation*}
with strict inequality whenever $\delta<K$ holds. According to \eqref{det-as-sum}, this means $\det(M_{B})$ never contributes to the coefficient of $t^{L^{2}-\delta}$ in $\det\big(A^{(\varepsilon)}(t)\big)$, and $\det(M_{B})$ does not contribute to the coefficient of $t^{L^{2}-\delta-1}$ whenever $\delta<K$ (i.e. $L<2K$). Thus, being entirely dictated by the contribution from $\det(M_{T})$, the theorem follows from \eqref{det-as-sum} and Lemma~\ref{top-block}.
\end{proof}

\begin{cor}\label{deg-conj-true-for-a_3=1}
Conjecture~\ref{degree-conj} is true when $a_{3}=1$.
\end{cor}

\begin{proof}
Part (i) of Theorem~\ref{lead-coeffs} tells us the degree of $\det\big(A^{(\varepsilon)}(t)\big)$ is $L^{2}-\delta$. This agrees with the prediction of Conjecture~\ref{degree-conj} because when $a_{3}=1$, we have 
\begin{equation*}
    \delta-K+2a_{3}-3=\delta-K-1<0\quad \implies\quad \max\{0,\delta-K+2a_{3}-3\}=0.
\end{equation*}
\end{proof}

\section{The Factorization of \texorpdfstring{$\det\big(A^{(\varepsilon)}(t)\big)$}{} when \texorpdfstring{$a_{3}=1$}{}}
The assumption $(a_1, a_2, a_3)=(a, a+b, 1)$ continues to be in effect in this section, as well as the notation
\begin{equation*}
K=\frac{a+2b-1}{3},\quad L=\frac{2a+b+1}{3},\quad \text{and the range}\quad K+1\leq L\leq 2K.
\end{equation*}
Our goal is to prove that $\det\big(A^{(\varepsilon)}(t)\big)$ has no integer roots $t\ge L=\frac{a_1+a_2+a_3}{3}$. 
Towards this goal, we shall gather information about the factor structure of $\det\big(A^{(\varepsilon)}(t)\big)$. Our first theorem shows that $\det\big(A^{(\varepsilon)}(t)\big)$ has three ``clusters'' of integer roots. Then, since we know the degree of $\det\big(A^{(\varepsilon)}(t)\big)$ from Theorem~\ref{lead-coeffs}, it will be a matter of analyzing a leftover factor that the known integer roots do not account for.

\begin{thrm}\label{roots}
There are three groups of integer roots of $\det\big(A^{(\varepsilon)}(t)\big)$:

{\bf a.} Nonnegative roots: $r$ for $0\le r \le L-1$. The multiplicity of the root $r$ is at least
\begin{equation*}\quad m_{\varepsilon}(r):=\begin{cases}
        L-r & \text{if}\ r\equiv\varepsilon\!\pmod{2}, \\
        L-r-1 & \text{if}\ r\not\equiv\varepsilon\!\pmod{2}.
    \end{cases}
    \end{equation*}

{\bf b.} Small negative roots: $-r$ for $1\le r \le K-1$.
The multiplicity of the root $-r$ is at least 
\begin{equation*}
    n(r):=\begin{cases}
        L-2r & \text{for}\ 1\leq r\leq \delta-1, \\
        K-r & \text{for}\ \delta\leq r\leq K-1.
    \end{cases}
\end{equation*}

{\bf c.}  Large negative roots: $-r$ with $L\le r\le 2L-1$ 
The multiplicity of the root $-r$ is at least
\begin{equation*}
     q_{\varepsilon}(r):=\begin{cases}
        \omega(r)+1 & \text{if}\ r\not\equiv \varepsilon\!\pmod{2}, \\
        \omega(r) & \text{if}\ r\equiv \varepsilon\!\pmod{2}
    \end{cases} 
\end{equation*}
where $\omega(r):=\min\{\delta-1,r-L,2L-1-r\}$.
\end{thrm}

Before beginning the proof, we observe (in connection with the large negative roots) that
\begin{equation*}
    \omega(r)=\min\{K,2L-1-r\}-\max\{L+K+1-r,1\}+1;
\end{equation*}
This alternate form of $\omega(r)$ is the one in which the multiplicities stated in part c. of the theorem will be expressed in the proof.

\begin{proof}
We will use the following notation: $C_j$ is the $j$th column of $A$, $R_{\ell}$ is the $\ell$th row of $A_1$ and $R_{\ell}'$ is the $\ell$th row of $A_2$ (i.e. the $(L+\ell)$th row of $A^{\varepsilon}(t)$).

In order to prove that $r$ is  a root of $\mathrm{det}(A^{\varepsilon}(t))$ with multiplicity at least $m$, we will exhibit $m$ linearly independent vectors in the kernel of $A^{\varepsilon}(r)$ or $(A^{\varepsilon}(r))^T$ (column relations or row relations), or the kernel of a matrix obtained from $A^{\varepsilon}(r)$ or $(A^{\varepsilon}(r))^T$ via row and column operations which preserve the determinant. This will imply the desired multiplicity for the root due to the Smith Normal Form Theorem for polynomial matrices.

{\bf a.}
Let $0\le r \le L-1$. Let $1\le i'\le L-r$ and $i:=i'+r$. Excluding the entry in the last column, the entries in row $i$ of $A_1(r)$ are the same as the entries in corresponding positions in row $i'$ of $A_2(r)$, as $\binom{r}{i'+r-j+K}=\binom{r}{j-i'-K}$.
 Thus there are $L-r$ pairs of rows that are the same except possibly for the last entry. The last entry in row $i$ of $A_1(r)$ is $(-1)^{L-K+i}$ and the last entry in row $i'$ of $A_2(r)$ is
$(-1)^{L-K+i'+\varepsilon}$.
Therefore row $i$ of $A_1(r)$ is equal to row $i'$ of $A_2(r)$ when $r=i-i'\equiv \varepsilon\ (\text{mod}\, 2)$.

Thus we have  $L-r$ linearly independent row relations when $r\equiv \varepsilon \ (\text{mod}\, 2)$, and $L-r-1$ row relations when $r\equiv 1+\varepsilon \ (\text{mod}\, 2)$ (in the latter case, the row relations are obtained by taking the differences of row $i$ in $A_1$ and row $i'$ in $A_2$; the results of all these differences for $0\le i'\le L-r$ and $i=r+i'$ are equal to each other).

{\bf b. and c.}
Let $1\le r \le L-K-1$.
Perform the following row operations:
(1.) For each $r+1\le \ell \le L$ replace $R_{\ell}$ by 
$R_{\ell} + \sum_{i=1}^r\binom{r}{i}R_{\ell -i}$.
 The entry in position $j$ in row $\ell$ of the new matrix is
\begin{equation*}
    \sum_{i=0}^r \binom{r}{i} \binom{t}{\ell -i-j+K}=\binom{r+t}{\ell -j+K}.
\end{equation*}
When we plug in $t=-r$ all entries in these rows become zero except for the entry in column $j=\ell+K$, which is equal to 1.

(2.) For each $r\le \ell'\le L$ replace $R'_{L-\ell'}+\sum_{i=1}^r \binom{r}{i}R'_{L-\ell'+i}$ (recall that $R'_{L-\ell'}$ is row $2L-\ell'$ of $A^{\varepsilon}(t)$). The entry in position $j$ in row $2L-\ell'$
of the new matrix is 
\begin{equation*}
    \sum_{i=0}^r \binom{r}{i}\binom{t}{j-L+\ell'-i-K}=\binom{t+r}{j-L+\ell'-K}.
\end{equation*}
 When we plug in $t=-r$, all entries in these rows become zero except for the entry in column $j=L+K-\ell'$, which is equal to 1.

Let $A'(t)$ denote the new matrix obtained after these row operations. We identify pairs $(\ell, \ell')$ such that row $\ell$ is equal to row $2L-\ell'$ in $A'(-r)$. This occurs if $\ell +K=L+K-\ell'$, i.e. $\ell = L-\ell'$. We want $\ell'\ge r$ and $\ell\ge r+1$, so there is one such pair for each choice of $\ell'\in \{r, r+1, \ldots, L-r-1\}$. For $2r<L$, there are $L-2r$ such pairs, therefore the root $-r$ has multiplicity at least $L-2r$. 

For $L-K\le r \le K-1$ and also for $L\le r\le 2L-1$, 
we consider the following linear combinations of columns:
\begin{equation}\label{comb}
    \sum_{i=0}^r \binom{r}{i} C_{m+i}
\end{equation}
for a range of values of the parameter $m$ which will be determined. We do not wish to include $C_{2L}$ in the linear combination, and therefore we restrict ourselves to considering  $1\le m\le 2L-1-r$ (in order for each index $m+i$ appearing in (\ref{comb}) to be a valid column index).

We will identify  values of $m$ that make the linear combination (\ref{comb}) equal to zero when we plug in $t=-r$. We start by recording the entries in each row of (\ref{comb}). We will discuss entries in the top part (rows indexed by $\ell$ with $1\le \ell \le L$) and bottom part (rows indexed by $L+\ell$ with $1\le \ell \le L$) separately.

Let $1\le \ell \le L$. The entry of (\ref{comb}) in row $\ell$ is
\begin{equation*}
    \sum_{i=0}^r \binom{r}{i} \binom{t}{\ell -m-i+K}=\binom{t+r}{\ell-m+K}.
\end{equation*}
When $t=-r$ all entries become zero except for $\ell=m-K$. Therefore the top part of (\ref{comb}) is equal to zero provided that $m-K$ is not a valid row index, i.e.  $m\le K$ or $m>K+L$. Since $m\le 2L-1-r$, $m$ cannot be greater than $K+L$, so we restrict ourselves to considering $m\le \min(K, 2L-1-r)$.

The entry of (\ref{comb}) in row $L+\ell$ is
\begin{align*}
    \sum_{i=0}^r\binom{r}{i}\binom{t}{m+i-\ell - K} &
    = \sum_{i=0}^r\binom{r}{r-i}\binom{t}{m+i-\ell-K} \\
    & = \sum_{j=0}^r\binom{r}{j}\binom{t}{m+r-j-\ell-K}
    = \binom{r+t}{m+r-\ell -K}.
\end{align*}
When $t=-r$ all entries become zero except for $\ell=m+r-K.$
Therefore the bottom part of (\ref{comb}) is zero provided that $m+r-K$ is not a valid row index, i.e. $m\le K-r$ or $m>L+K-r$.

For $L-K\le r\le K-1$, we obtain $K-r$ relations, one for each $1\le m\le K-r$. This finishes the proof for part {\bf b.}.

For $r\ge L$, $m\le K-r$ is not possible, so we must have  $m>L+K-r$. In this case, we conclude that the linear combination (\ref{comb}) becomes zero for $t=-r$ precisely for 
\begin{equation*}
    \max\{K+L-r+1, 1\}\le m \le \min\{K, 2L-r-1\}.
\end{equation*}
The number of relations obtained this way is 
\begin{equation*}
    \min\{K, 2L-r-1\}-\max\{K+L-r+1, 1\}+1=\omega(r).
\end{equation*}
This finishes the proof of part c. in the case $r\equiv \varepsilon \ (\text{mod}\, 2)$. 

For the case $r\not\equiv \varepsilon \ (\text{mod}\, 2)$, we need to consider a different type of column relations.

Consider the following linear combinations of columns:
\begin{equation}\label{comb2}
    \sum_{i=0}^{r-1} \binom{r-1}{i} C_{m+i}
\end{equation}
for some range of values of $m$, which will be determined. 
Note that we must have $1\le m \le 2L-r$ for all the indices $m+i$ appearing in (\ref{comb2}) to be valid column indices (we do not wish to include the last column $C_{2L}$ in the linear combination).
We will identify the values of $m$ for which (\ref{comb2}) becomes equal to the last column $C_{2L}$ when we plug in $t=-r$.

We begin by recording the entries of (\ref{comb2}) in each row. We will discuss the entries in the top part (rows indexed by $\ell$ with $1\le \ell \le L$) and bottom part (rows indexed by $L+\ell$ with $1\le \ell \le L$) separately.

Let $1\le \ell \le L$. The entry of (\ref{comb2}) in row $\ell $ 
\begin{equation*}
    \sum_{i=0}^{r-1}\binom{r-1}{i}\binom{t}{\ell-m-i+K}=\binom{t+r-1}{\ell -m+K}.
\end{equation*}
When we plug in $t=-r$, this becomes $\displaystyle \binom{-1}{\ell-m+K}=(-1)^{\ell-m+K}$, provided that $\ell-m+K\ge 0$,  matching the corresponding entries in $(-1)^{m+L}C_{2L}$.
The top part of (\ref{comb2}) is equal to the top part of $(-1)^{m+L}C_{2L}$ provided that $\ell -m +K\ge 0$ for all $1\le \ell\le L$, i.e. $m\le K+1$.

The entry of (\ref{comb2}) in row $L+\ell$ of $A_2$ is
\small
\begin{align*}
    \sum_{i=0}^{r-1}\binom{r-1}{i}\binom{t}{m+i-\ell - K} &
    = \sum_{i=0}^{r-1}\binom{r-1}{r-1-i}\binom{t}{m+i-\ell-K}\\
    & = \sum_{j=0}^{r-1}\binom{r-1}{j}\binom{t}{m+r-1-j-\ell-K}
    = \binom{r+t-1}{m+r-1-\ell -K}.
\end{align*}
\normalsize
When we plug in $t=-r$, this becomes $\displaystyle \binom{-1}{m+r-1-\ell -K}=(-1)^{m+r-1-\ell -K},$ provided that $m+r-1-\ell -K\ge 0$.
Recalling that the assumption $r\not\equiv \varepsilon\ (\text{mod}\, 2)$ is in effect, we see that 
this matches the corresponding entries in $(-1)^{m+L}C_{2L}$.
 Therefore the bottom part of (\ref{comb2}) is equal to the bottom part of $(-1)^{m+L}C_{2L}$ provided that 
 $m+r-1-\ell -K\ge 0$ for all $1\le \ell \le L$, i.e. $m\ge L+K+1-r$.

To summarize, the linear combination  (\ref{comb2}) becomes equal to $(-1)^{m+L}C_{2L}$  when we plug in $t=-r$ provided that $m$ is in the range
\begin{equation*}
    \max\{1, L+K+1-r\} \le m \le \min\{2L-r, K+1\}.
\end{equation*}
The number of column relations obtained this way is 
\begin{equation*}
    \min\{2L-r, K+1\}-\max\{1, L+K+1-r\} +1=\omega(r)+1.
\end{equation*}
\end{proof}

In view of Theorem~\ref{roots} and Theorem~\ref{lead-coeffs}, we will write $\det\big(A^{(\varepsilon)}(t)\big)$ in the following form:
\begin{equation}\label{factorization-of-detA}
    \det\big(A^{(\varepsilon)}(t)\big)=(-1)^{K+\varepsilon}\Lambda_{1}\Lambda_{2}\cdot P^{(\varepsilon)}(t)\cdot Q(t)\cdot R^{(\varepsilon)}(t)\cdot S^{(\varepsilon)}(t),
\end{equation}
where $P^{(\varepsilon)}(t)$, $Q(t)$ and $R^{(\varepsilon)}(t)$ are the products of the linear factors obtained from the roots described in the theorem, and $S^{(\varepsilon)}(t)$ is the remaining factor. (Notice that $Q(t)$ is independent of $\varepsilon$; the absence of the superscript is intentional.) More precisely, we have 
\begin{equation}\label{linear-factors}
    P^{(\varepsilon)}(t)=\prod_{r=0}^{L-1}(t-r)^{m_{\varepsilon}(r)},\ \ Q(t)=\prod_{r=1}^{K-1}(t+r)^{n(r)},\ \ \text{and}\ \ R^{(\varepsilon)}(t)=\prod_{r=L}^{2L-1-\varepsilon}(t+r)^{q_{\varepsilon}(r)}
\end{equation}
where $m_{\varepsilon}(r), n(r), q_{\varepsilon}(r)$ are as defined in Theorem~\ref{roots}.

Our aim now is to describe as many properties of $S^{(\varepsilon)}(t)$ as we can with the eventual goal of proving it does not have any integer roots greater than $L-1$. We can achieve a complete description when $S^{(\varepsilon)}(t)$ has degree at most $2$, which occurs when $L\geq 2K-2$ as well as when $L=2K-3$ and $\varepsilon=0$. In anticipation of the next three proofs, we mention an easy but useful reformulation of $n(r)$ from Theorem~\ref{roots}, namely $n(r)=K-r+\max\{0,\delta-r\}$.

\begin{obs}\label{deg-of-S}
The degree of $S^{(\varepsilon)}(t)$ is given by
\begin{equation*}
    \deg\big(S^{(\varepsilon)}(t)\big)=2\left\lfloor\frac{K-\delta+\varepsilon}{2}\right\rfloor.
\end{equation*}
In particular, $S^{(1)}(t)$ and $S^{(0)}(t)$ have the same degree when $L$ is even. When $L$ is odd, we instead have $\deg\big(S^{(0)}(t)\big)=\deg\big(S^{(1)}(t)\big)-2$.
\end{obs}

\begin{proof}
We obtain $\deg\big(S^{(\varepsilon)}(t)\big)$ by subtracting the degrees of $P^{(\varepsilon)}(t)$, $Q(t)$, and $R^{(\varepsilon)}(t)$ from the degree of $\det\big(A^{(\varepsilon)}(t)\big)$, the last of which is $L^{2}-\delta$ per part (i) of Theorem~\ref{lead-coeffs}.

The degree of $P^{(\varepsilon)}(t)$ is:
\begin{align*}
    \sum_{r=0}^{L-1}m_{\varepsilon}(r) & =\sum_{r=1}^{L}L-\sum_{r=1}^{L}(r-1)-\sum_{\substack{0 \leq r\leq L-1 \\ r\not\equiv \varepsilon\, (\text{mod}\, 2)}}1 \\
    & =L^{2}-\frac{L(L+1)}{2}+L-\#\{0\leq r\leq L-1:r\not\equiv\varepsilon\, (\text{mod}\, 2)\}=\frac{L^{2}+L}{2}-\left\lfloor\frac{L+\varepsilon}{2}\right\rfloor.
\end{align*}
The degree of $Q(t)$ is:
\begin{align*}
    \sum_{r=1}^{K-1}n(r) & =\sum_{r=1}^{K-1}(K-r)+\sum_{r=1}^{\delta-1}(\delta-r) \\
    & = K(K-1)-\frac{K(K-1)}{2}+\delta(\delta-1)-\frac{\delta(\delta-1)}{2}=\frac{K^{2}-K+\delta^{2}-\delta}{2}.
\end{align*}
For $R^{(\varepsilon)}(t)$, it is harmless to drop $\varepsilon$ from the top index for $\omega(r)$ because $\omega(2L-1)=0$:
\begin{align*}
    \sum_{r=L}^{2L-1-\varepsilon}q_{\varepsilon}(r) & = \sum_{r=L}^{2L-1}\omega(r)+\sum_{\substack{L\leq r\leq 2L-1-\varepsilon \\ r\equiv 1-\varepsilon\, (\text{mod}\, 2)}}1 \\
    & = \sum_{s\geq 1}\#\{L\leq r\leq 2L-1:\omega(r)\geq s\}+\left\lfloor\frac{L+1-\varepsilon}{2}\right\rfloor \\ 
    & =\sum_{s=1}^{\delta-1}(L-2s)+\left\lfloor\frac{L+1-\varepsilon}{2}\right\rfloor \\
    & =L(\delta-1)-\delta(\delta-1)+\left\lfloor\frac{L+1-\varepsilon}{2}\right\rfloor=K(\delta-1)+\left\lfloor\frac{L+1-\varepsilon}{2}\right\rfloor.
\end{align*}
The sum of the three calculated degrees is
\begin{align}\label{sum-of-degrees}
    \deg(P^{(\varepsilon)})+\deg(Q)+\deg(R^{(\varepsilon)}) & =LK+\delta^2+K(\delta-1)-\left\lfloor\frac{L+\varepsilon}{2}\right\rfloor+\left\lfloor\frac{L+1-\varepsilon}{2}\right\rfloor \nonumber\\
    & =L^2+\delta-2\left\lfloor\frac{L+\varepsilon}{2}\right\rfloor.
\end{align}
Subtracting \eqref{sum-of-degrees} from $L^{2}-\delta$ and using $L=K+\delta$ reveals
\begin{equation*}
    \deg\big(S^{(\varepsilon)}(t)\big)=2\left\lfloor\frac{K-\delta+\varepsilon}{2}\right\rfloor.
\end{equation*}
Noting that $K-\delta\equiv L\pmod{2}$ justifies the remainder of the observation.
\end{proof}

In the case $\delta=K$ (i.e. $L=2K$), note that Observation~\ref{deg-of-S} gives $\deg\big(S^{(\varepsilon)}(t)\big)=0$, meaning $\det\big(A^{(\varepsilon)}(t)\big)$ has no roots other than those found in Theorem~\ref{roots}. Therefore, for the rest of this section, we will assume $1\leq\delta<K$ (or equivalently $K+1\le L<2K$).

Our next lemma finds the sum of the roots of $S^{(\varepsilon)}(t)$.

\begin{lem}\label{sum-of-S-roots}
For $1\leq \delta<K$, the sum of the roots of $S^{(\varepsilon)}(t)$ is $\frac{1}{2}L(\delta-K+1-2\varepsilon)$.
\end{lem}

\begin{proof}
We compute the sum of the roots of $P^{(\varepsilon)}(t)$, $Q(t)$, and $R^{(\varepsilon)}(t)$. Since we know the first and second coefficients of $\det\big(A^{(\varepsilon)}(t)\big)$ from Theorem~\ref{lead-coeffs}, we will then be able to find the sum of the roots of $S^{(\varepsilon)}(t)$.

For $P^{(\varepsilon)}(t)$, the sum of the roots is
\begin{equation}\label{P-root-sum}
    \sum_{r=0}^{L-1}r\cdot m_{\varepsilon}(r)=\sum_{r=0}^{L-1}r(L-r)-\sum_{\substack{0\leq r\leq L-1 \\ r\not\equiv\varepsilon\, (\text{mod}\, 2)}}r 
    =\frac{1}{6}L(L^{2}-1)-\sum_{\substack{0\leq r\leq L-1 \\ r\not\equiv\varepsilon\, (\text{mod}\, 2)}}r.
\end{equation}
For $Q(t)$, the sum of the roots is
\begin{equation}\label{Q-root-sum}
    -\sum_{r=1}^{K-1}r\cdot n(r)=-\sum_{r=1}^{K-1}r\big(K-r+\max\{0,\delta-r\}\big)=-\frac{1}{6}\big(K(K^{2}-1)+\delta(\delta^{2}-1)\big).
\end{equation}
For $R^{(\varepsilon)}(t)$, recall that $\omega(2L-1)=0$ regardless of the choice of $\varepsilon$, so
\begin{align*}
    -\sum_{r=L}^{2L-1-\varepsilon}r\cdot q_{\varepsilon}(r) & =-\left(\sum_{r=L}^{2L-1}r\cdot\omega(r)+\sum_{\substack{L\leq r\leq 2L-1-\varepsilon \\ r\equiv 1-\varepsilon\, (\text{mod}\, 2)}} r\right) 
    & =-\sum_{s=1}^{\delta-1}\left(\sum_{r=L+s}^{2L-1-s}r\right)-\sum_{\substack{L\leq r\leq 2L-1-\varepsilon \\ r\equiv 1-\varepsilon\, (\text{mod}\, 2)}} r.
\end{align*}
For a fixed $s$, the inner sum is equal to $\frac{(3L-1)(L-2s)}{2}$; thus we obtain
\begin{equation}\label{R-root-sum}
    -\sum_{r=L}^{2L-1-\varepsilon}r\cdot q_{\varepsilon}(r)=-\frac{1}{2}K(3L-1)(\delta-1)-\sum_{\substack{L\leq r\leq 2L-1-\varepsilon \\ r\equiv 1-\varepsilon\, (\text{mod}\, 2)}} r.
\end{equation}

The parity component from \eqref{P-root-sum} combines very nicely with the same from \eqref{R-root-sum}. Indeed, when $\varepsilon=0$, the former sum runs over all odd integers from $0$ to $L-1$ while the latter sum runs over all odd integers from $L$ to $2L-1$. Combining them gives a total of $L^{2}$. When $\varepsilon=1$, the same argument shows that the parity sums capture all even integers from $0$ to $2L-2$, whence combining the sums gives a total of $L(L-1)$. Succinctly,
\begin{align*}
    \sum_{\substack{0\leq r\leq L-1 \\ r\not\equiv\varepsilon\, (\text{mod}\, 2)}}r+\sum_{\substack{L\leq r\leq 2L-1-\varepsilon \\ r\equiv 1-\varepsilon\, (\text{mod}\, 2)}} r & =\begin{cases}
        L^{2} & \text{if}\ \varepsilon=0, \\
        L(L-1) & \text{if}\ \varepsilon=1.
    \end{cases} \\
    &=L^{2}-\varepsilon L.
\end{align*}
Using this, we add \eqref{P-root-sum}, \eqref{Q-root-sum}, and \eqref{R-root-sum} to get the sum of the roots given in Theorem (\ref{roots}):
\begin{equation*}
    \frac{1}{6}L(L^{2}-1)-\frac{1}{6}K(K^{2}-1)-\frac{1}{6}\delta(\delta^{2}-1)-\frac{1}{2}K(3L-1)(\delta-1)-(L^{2}-\varepsilon L).
\end{equation*}
Recalling that $\delta=L-K$, the above displayed expression can be simplified to
\begin{equation*}
    -L(K+1)(\delta-1)-\frac{1}{2}K(K+1)-(1-\varepsilon)L.
\end{equation*}

To obtain the sum of the roots of $S^{(\varepsilon)}(t)$, we calculate the difference between the value from part (ii) of Theorem~\ref{lead-coeffs} and the sum of the integer roots just determined:
\small
\begin{equation*}
    -\left(\frac{1}{2}\delta(2LK+\delta-1)\right)-\left(-L(K+1)(\delta-1)-\frac{1}{2}K(K+1)-(1-\varepsilon)L\right)=\frac{1}{2}L(\delta-K+1-2\varepsilon).
\end{equation*}
\normalsize
\end{proof}

Our final task here is to determine a specific value of $S^{(\varepsilon)}(t)$, namely its value at $t=-K$. We do this because when $\deg\big(S^{(\varepsilon)}(t)\big)=2$, we can write $S^{(\varepsilon)}(t)=t^{2}-\alpha t+\beta$ where $\alpha$ is the sum of the roots of $S^{(\varepsilon)}(t)$. When $t=-K$, the constant term $\beta=S^{(\varepsilon)}(-K)-K^{2}-\alpha K$, meaning we can completely determine $S^{(\varepsilon)}(t)$ when its degree is $2$.

From \eqref{factorization-of-detA}, we have
\begin{equation}\label{eval-of-S}
    S^{(\varepsilon)}(-K)=\frac{\det\big(A^{(\varepsilon)}(-K)\big)}{(-1)^{K+\varepsilon}\Lambda_{1}\Lambda_{2}\cdot P^{(\varepsilon)}(-K)\cdot Q(-K)\cdot R^{(\varepsilon)}(-K)}.
\end{equation}
The value of the numerator is given in Theorem~\ref{detA-not-identically-zero}, while $\Lambda_{1}$ and $\Lambda_{2}$ are given in Theorem~\ref{lead-coeffs}. It remains then to compute $P^{(\varepsilon)}(-K)$, $Q(-K)$, and $R^{(\varepsilon)}(-K)$. After doing so, we will simplify \eqref{eval-of-S} to arrive at a tractable expression of $S^{(\varepsilon)}(-K)$. To simplify notation in the upcoming arguments, we define
\begin{equation*}
    U_{\varepsilon}:=\prod_{\substack{0\, \leq\, r\,\leq\, L-1 \\ r\, \not\equiv\, \varepsilon\, (\text{mod}\, 2)}}(K+r)\qquad \text{and}\qquad V_{\varepsilon}:=\prod_{\substack{L\, \leq\, r\, \leq\, 2L-1-\varepsilon \\ r\, \equiv\, 1-\varepsilon\, (\text{mod}\, 2)}}(-K+r)
\end{equation*}
These will allow us to write the linear factors of $P^{(\varepsilon)}(t)$ and $R^{(\varepsilon)}(t)$ with a ``uniform'' exponent in what follows.

\begin{obs}\label{factor-evals-at-negative-K}
We have the following evaluations at $t=-K$:
\begin{equation*}
    P^{(\varepsilon)}(-K)=(-1)^{\deg(P^{(\varepsilon)})}\cdot\frac{\prod\limits_{r=0}^{L-1}(K+r)!}{\big((K-1)!\big)^{L}}\cdot\frac{1}{U_{\varepsilon}},\qquad Q(-K)=\frac{(-1)^{\deg(Q)}\big((K-1)!\big)^{K+\delta-2}}{\left(\prod\limits_{r=0}^{K-2}r!\right)\left(\prod\limits_{r=0}^{\delta-2}(K-\delta+r)!\right)},
\end{equation*}
\begin{equation*}
    \text{and}\qquad R^{(\varepsilon)}(-K)=\prod_{r=0}^{\delta-2}\frac{(L+\delta-r-2)!}{(\delta+r)!}\cdot V_{\varepsilon}.
\end{equation*}
\end{obs}

\begin{proof}
Starting from \eqref{linear-factors} and appealing to Theorem~\ref{roots}, we begin with $P^{(\varepsilon)}(-K)$:
\begin{align*}
    P^{(\varepsilon)}(-K) & =\prod_{r=0}^{L-1}(-K-r)^{m_{\varepsilon}(r)} \\ 
    & =(-1)^{\deg(P^{(\varepsilon)})}\prod_{r=0}^{L-1}(K+r)^{m_{\varepsilon}(r)}=(-1)^{\deg(P^{(\varepsilon)})}\cdot \frac{\prod\limits_{r=0}^{L-1}(K+r)^{L-r}}{U_{\varepsilon}}.
\end{align*}
It therefore suffices to show $\prod_{r=0}^{L-1}(K+r)^{L-r}=\frac{1}{((K-1)!)^{L}}\prod_{r=0}^{L-1}(K+r)!$ to prove the form of $P^{(\varepsilon)}(-K)$ in the observation statement. We do this by writing out the given product as entries in an array:
\begin{equation*}
    \prod_{r=0}^{L-1}(K+r)^{L-r}\quad\text{we express as}\quad \begin{matrix}
        K & \\
        K & K+1 \\
        K & K+1 & K+2 \\
        \vdots & \vdots & \vdots & \ddots \\
        K & K+1 & \cdots & \cdots & K+(L-1)
    \end{matrix}.
\end{equation*}
The product in row $r$ $(0\leq r\leq L-1)$ is given by $\frac{(K+r)!}{(K-1)!}$, which immediately yields
\begin{equation*}
    \prod_{r=0}^{L-1}(K+r)^{L-r}=\prod_{r=0}^{L-1}\frac{(K+r)!}{(K-1)!}\quad\implies\quad P^{(\varepsilon)}(-K)=(-1)^{\deg(P^{(\varepsilon)})}\cdot\frac{\prod\limits_{r=0}^{L-1}(K+r)!}{\big((K-1)!\big)^{L}}\cdot\frac{1}{U_{\varepsilon}}.
\end{equation*}

Turning to $Q(-K)$, we write
\begin{align*}
    Q(-K) & =\prod_{r=1}^{K-1}(-K+r)^{n(r)} \\
    & =(-1)^{\deg(Q)}\prod_{r=1}^{K-1}(K-r)^{K-r+\max\{0,\,\delta-r\}} \\
    & =(-1)^{\deg(Q)}\left(\prod_{r=1}^{K-1}(K-r)^{K-r}\right)\left(\prod_{r=1}^{\delta-1}(K-r)^{\delta-r}\right).
\end{align*}
Using an array for each product above (as we did for $P^{(\varepsilon)}(-K)$), one finds
\begin{equation*}
    \prod_{r=1}^{K-1}(K-r)^{K-r}=\prod_{r=1}^{K-1}\frac{(K-1)!}{(K-1-r)!}\qquad \text{and}\qquad \prod_{r=1}^{\delta-1}(K-r)^{\delta-r}=\prod_{r=1}^{\delta-1}\frac{(K-1)!}{(K-1-r)!}.
\end{equation*}
Re-indexing these products to begin at $r=0$, we reach the desired expression:
\begin{equation*}
    Q(-K)=(-1)^{\deg(Q)}\cdot \frac{\big((K-1)!\big)^{K+\delta-2}}{\left(\prod\limits_{r=0}^{K-2}r!\right)\left(\prod\limits_{r=0}^{\delta-2}(K-\delta+r)!\right)}.
\end{equation*}

Only $R^{(\varepsilon)}(-K)$ remains. Write
\begin{equation*}
    R^{(\varepsilon)}(-K)=\prod_{r=L}^{2L-1-\varepsilon}(-K+r)^{q_{\varepsilon}(r)}=\prod_{r=1}^{\delta-1}\left(\prod_{s=L+r}^{2L-1-r}(s-K)\right)\cdot V_{\varepsilon}.
\end{equation*}
Using $\delta=L-K$, the inner product (over $s$ for fixed $r$) can be manipulated to our advantage:
\begin{equation*}
    \prod_{s=L+r}^{2L-1-r}(s-K)=\prod_{s=r}^{L-r-1}(\delta+s)=\prod_{s=0}^{L-2r-1}(\delta+r+s)=\frac{\big(\delta+r+(L-2r-1)\big)!}{(\delta+r-1)!}.
\end{equation*}
Hence, after shifting the outer product index to start at $r=0$, we have
\begin{equation*}
    R^{(\varepsilon)}(-K)=\prod_{r=0}^{\delta-2}\frac{(L+\delta-r-2)!}{(\delta+r)!}\cdot V_{\varepsilon}.
\end{equation*}
\end{proof}

\begin{lem}\label{denominator-evaluation}
Concerning the denominator of \eqref{eval-of-S}, we have
\begin{equation*}
\Lambda_{1}\Lambda_{2}P^{(\varepsilon)}(-K)Q(-K)R^{(\varepsilon)}(-K)=(-1)^{\deg(P^{(\varepsilon)})+\deg(Q)}\frac{(\delta-1)!}{(K-1)!}\Big|\det\big(A^{(\varepsilon)}(-K)\big)\Big|\frac{V_\varepsilon}{U_\varepsilon}.
\end{equation*}
\end{lem}

\begin{proof}
We will first find and simplify expressions for $\Lambda_{1}P^{(\varepsilon)}(-K)Q(-K)$ and $\Lambda_{2}R^{(\varepsilon)}(-K)$ using Observation~\ref{factor-evals-at-negative-K}. Then we will multiply them together to reach the assertion of the lemma.

First of all,
\begin{align*}
    \Lambda_{1}P^{(\varepsilon)}(-K) & =\left(\prod_{q=0}^{L-1}\frac{q!}{(q+K)!}\right)\left((-1)^{\deg(P^{(\varepsilon)})}\cdot\frac{\prod\limits_{r=0}^{L-1}(K+r)!}{\big((K-1)!\big)^{L}}\cdot\frac{1}{U_{\varepsilon}}\right) \\
    & =\frac{(-1)^{\deg(P^{(\varepsilon)})}}{\big((K-1)!\big)^{L}}\cdot \prod\limits_{q=0}^{L-1}q!\cdot \frac{1}{U_{\varepsilon}}.
\end{align*}
Multiplied by $Q(-K)$, we have
\begin{align*}
    \Lambda_{1}P^{(\varepsilon)}(-K)Q(-K) & =\left(\frac{(-1)^{\deg(P^{(\varepsilon)})}}{\big((K-1)!\big)^{L}}\cdot \prod\limits_{q=0}^{L-1}q!\cdot \frac{1}{U_{\varepsilon}}\right)\left(\frac{(-1)^{\deg(Q)}\big((K-1)!\big)^{K+\delta-2}}{\left(\prod\limits_{r=0}^{K-2}r!\right)\left(\prod\limits_{r=0}^{\delta-2}(K-\delta+r)!\right)}\right) \nonumber \\
    & =\frac{(-1)^{\deg(P^{(\varepsilon)})+\deg(Q)}}{\big((K-1)!\big)^{2}}\left(\prod_{q=K-1}^{L-1}q!\right)\left(\prod_{r=0}^{\delta-2}\frac{1}{(K-\delta+r)!}\right)\frac{1}{U_{\varepsilon}}.
\end{align*}
Notice that the first product's $q=K-1$ factor is $(K-1)!$, which we can extract to cancel a factor of $(K-1)!$ from the first fraction's denominator. Then we can re-index the first product (now running from $q=K$ to $q=L-1$) to start at $q=0$:
\begin{equation}\label{Lambda1-P-Q}
    \Lambda_{1}P^{(\varepsilon)}(-K)Q(-K)=\frac{(-1)^{\deg(P^{(\varepsilon)})+\deg(Q)}}{(K-1)!}\left(\prod_{q=0}^{\delta-1}(K+q)!\right)\left(\prod_{r=0}^{\delta-2}\frac{1}{(K-\delta+r)!}\right)\frac{1}{U_{\varepsilon}}.
\end{equation}

Next, we use several index shifts in the following calculation:
\begin{align}\label{Lambda2-R}
    \Lambda_{2}R^{(\varepsilon)}(-K) & =\left(\prod_{q=0}^{L-2}\frac{q!}{(q+\delta)!}\right)\left(\prod_{r=0}^{\delta-2}\frac{(L+\delta-r-2)!}{(\delta+r)!}\cdot V_{\varepsilon}\right) \nonumber \\
    & = \left(\prod_{q=0}^{L-\delta-1}\frac{q!}{(q+\delta)!}\cdot \prod_{q=L-\delta}^{L-2}\frac{q!}{(q+\delta)!}\right)\left(\prod_{r=L-\delta}^{L-2}\frac{(\delta+r)!}{(L+\delta-r-2)!}\cdot V_{\varepsilon}\right) \nonumber \\
    & =\prod_{q=0}^{L-2}q!\cdot \prod_{q=0}^{K-1}\frac{1}{(\delta+q)!}\cdot\prod_{r=L-\delta}^{L-2}\frac{1}{(L+\delta-r-2)!}\cdot V_{\varepsilon} \nonumber \\
    & =\prod_{q=0}^{L-2}q!\cdot \prod_{q=\delta}^{L-1}\frac{1}{q!}\cdot\prod_{r=0}^{\delta-2}\frac{1}{(\delta+r)!}\cdot V_{\varepsilon} \nonumber \\
    & =\frac{1}{(L-1)!}\cdot \prod_{q=0}^{\delta-1}q!\cdot \prod_{r=0}^{\delta-2}\frac{1}{(\delta+r)!}\cdot V_{\varepsilon}.
\end{align}
Now the full product $\Lambda_{1}\Lambda_{2}P^{(\varepsilon)}(-K)Q(-K)R^{(\varepsilon)}(-K)$ is found by multiplying \eqref{Lambda1-P-Q} and \eqref{Lambda2-R}. Observe in \eqref{Lambda1-P-Q} that $\prod_{q=0}^{\delta-1}(K+q)!=(L-1)!\prod_{q=0}^{\delta-2}(K+q)!$, so the fraction $\frac{1}{(L-1)!}$ in \eqref{Lambda2-R} can be canceled. Moreover, by writing $\prod_{q=0}^{\delta-1}q!=(\delta-1)!\prod_{q=0}^{\delta-2}q!$ in \eqref{Lambda1-P-Q}, we can simplify the full product $\Lambda_{1}\Lambda_{2}P^{(\varepsilon)}(-K)Q(-K)R^{(\varepsilon)}(-K)$ down to
\begin{equation*}
    (-1)^{\deg(P^{(\varepsilon)})+\deg(Q)}\cdot \frac{(\delta-1)!}{(K-1)!}\cdot\prod_{q=0}^{\delta-2}\frac{q!(K+q)!}{(\delta+q)!(K-\delta+q)!}\cdot \frac{V_{\varepsilon}}{U_{\varepsilon}}.
\end{equation*}
The remaining displayed product indexed by $q$ is precisely $\Big|\det\big(A^{(\varepsilon)}(-K)\big)\Big|$ (Theorem~\ref{detA-not-identically-zero} with $a_{3}=1$), so the lemma is proved.
\end{proof}

\begin{lem}\label{value-of-S(-K)}
We have
\begin{equation*}
    S^{(\varepsilon)}(-K)=(-1)^{\frac{1}{2}\deg(S^{(\varepsilon)})}\cdot \prod_{\substack{\delta\, \leq\, r\, \leq\, K-1 \\ r\, \not\equiv\, K+1-\varepsilon\, (\emph{mod}\, 2)}}r\cdot \prod_{\substack{\delta+L\, \leq\, r\, \leq\, K+L-1 \\ r\, \equiv\, K+1-\varepsilon\, (\emph{mod}\, 2)}}r.
\end{equation*}
\end{lem}

\begin{proof}
Recall \eqref{eval-of-S}:
\begin{equation*}
    S^{(\varepsilon)}(-K)=\frac{\det\big(A^{(\varepsilon)}(-K)\big)}{(-1)^{K+\varepsilon}\Lambda_{1}\Lambda_{2}\cdot P^{(\varepsilon)}(-K)\cdot Q(-K)\cdot R^{(\varepsilon)}(-K)}.
\end{equation*}
By Lemma~\ref{denominator-evaluation}, we have
\begin{align*}
    S^{(\varepsilon)}(-K) & =\frac{\det\big(A^{(\varepsilon)}(-K)\big)}{(-1)^{K+\varepsilon}\left((-1)^{\deg(P^{(\varepsilon)})+\deg(Q)}\cdot \frac{(\delta-1)!}{(K-1)!}\cdot\big|\det\big(A^{(\varepsilon)}(-K)\big)\big|\cdot \frac{V_{\varepsilon}}{U_{\varepsilon}}\right)} \\[5pt]
    & =\frac{(-1)^{LK+2L+K+\varepsilon}}{(-1)^{K+\varepsilon+\deg(P^{(\varepsilon)})+\deg(Q)}}\cdot \frac{(K-1)!}{(\delta-1)!}\cdot\frac{U_{\varepsilon}}{V_{\varepsilon}}.
\end{align*}

For the sign factor, recall that we computed the degrees of $P^{(\varepsilon)}(t)$ and $Q(t)$ in the proof of Observation~\ref{deg-of-S}, and so
\begin{equation*}
    \deg(P^{(\varepsilon)})+\deg(Q)=LK+\delta^2-\left\lfloor\frac{L+\varepsilon}{2}\right\rfloor.
\end{equation*}
Thus,
\begin{equation*}
    \frac{(-1)^{LK+K+\varepsilon}}{(-1)^{K+\varepsilon+\deg(P^{(\varepsilon)})+\deg(Q)}}=(-1)^{\left\lfloor\frac{L+\varepsilon}{2}\right\rfloor-\delta^{2}}.
\end{equation*}
As $\delta^{2}\equiv \delta\pmod{2}$, we deduce the exponent of the sign factor is congruent to $\left\lfloor\frac{K-\delta+\varepsilon}{2}\right\rfloor$ modulo $2$. This is half the degree of $S^{(\varepsilon)}(t)$ by Observation~\ref{deg-of-S}, yielding
\begin{equation*}
    S^{(\varepsilon)}(-K)=(-1)^{\frac{1}{2}\deg(S^{(\varepsilon)})}\cdot\frac{(K-1)!}{(\delta-1)!}\cdot\frac{U_{\varepsilon}}{V_{\varepsilon}}.
\end{equation*}

It remains to simplify $\frac{(K-1)!}{(\delta-1)!}\cdot\frac{U_{\varepsilon}}{V_{\varepsilon}}$. To do so, recall 
\begin{equation*}
    U_{\varepsilon}=\prod_{\substack{0\, \leq\, r\,\leq\, L-1 \\ r\, \not\equiv\, \varepsilon\, (\text{mod}\, 2)}}(K+r)=\prod_{\substack{K\leq r\leq K+L-1 \\ r\, \not\equiv\, K+\varepsilon\, (\text{mod}\, 2)}}r\, \ \text{and}\, \ V_{\varepsilon}=\prod_{\substack{L\, \leq\, r\, \leq\, 2L-1-\varepsilon \\ r\, \equiv\, 1-\varepsilon\, (\text{mod}\, 2)}}(-K+r)=\prod_{\substack{\delta\leq r\leq L+\delta-1-\varepsilon \\ r\, \equiv\, K+1-\varepsilon\, (\text{mod}\, 2)}}r.
\end{equation*}
The factors of $U_{\varepsilon}$ are the integers of parity $K+1-\varepsilon$ in the interval $[K,K+L-1]$, and those of $V_{\varepsilon}$ are the integers of the same parity in $[\delta,\delta+L-1]$. (The removal of $\varepsilon$ from the latter upper bound is permissible; when $\varepsilon=1$, the parity condition in $V_{\varepsilon}$ excludes the odd index $2L-1$, so we may use $2L-1$ as the upper bound for either value of $\varepsilon$.) The two intervals intersect in the range $[K,\delta+L-1]$, so canceling those common factors reveals
\begin{equation*}
    \frac{U_{\varepsilon}}{V_{\varepsilon}}=\left(\prod_{\substack{\delta+L\le r\le K+L-1 \\ r\, \equiv\, K+1-\varepsilon\, (\text{mod}\, 2)}}r\right)\left(\prod_{\substack{\delta\le r\le K-1 \\ r\, \equiv\, K+1-\varepsilon\, (\text{mod}\, 2)}}\frac{1}{r}\right).
\end{equation*}
The first product is one of the two in the lemma statement. The second product interacts quite favorably with the ratio of factorials because
\begin{equation*}
    \frac{(K-1)!}{(\delta-1)!}=\prod_{r=\delta}^{K-1}r\quad\implies\quad \frac{(K-1)!}{(\delta-1)!}\cdot \prod_{\substack{\delta\le r\le K-1 \\ r\, \equiv\, K+1-\varepsilon\, (\text{mod}\, 2)}}\frac{1}{r}=\prod_{\substack{\delta\leq r\leq K-1 \\ r\, \not\equiv\, K+1-\varepsilon\, (\text{mod}\, 2)}}r,
\end{equation*}
giving the other product in the lemma statement and completing the proof.
\end{proof}

\section{Result for the Weak Lefschetz Property when \texorpdfstring{$a_{3}=1$}{}}

We have already seen in Corollary~\ref{fail-for-finitely-many-t} that WLP fails for at most finitely many $t\geq\frac{a_{1}+a_{2}+a_{3}}{3}$ for the ideal $I=(x^{a_{1}+t},y^{a_{2}+t},z^{a_{3}+t},x^{a_{1}}y^{a_{2}}z^{a_{3}})\subseteq \F[x,y,z]$ provided $a_{1},a_{2},a_{3}$ are pairwise distinct with sum divisible by $3$ and $a_{1}+a_{3}\leq a_{2}\leq 2a_{1}-a_{3}$. Our goal in this brief concluding section is to show for $(a_{1},a_{2},a_{3})=(a,a+b,1)$ that this ideal enjoys WLP for $1\leq b\leq 3$ and all $t\geq \frac{2a+b+1}{3}$; it holds also when $b=4$ and $t\geq \frac{2a+b+1}{3}$ is even.

\begin{cor}\label{no-roots-greater-than}
If $1\leq b\leq 3$, then the ideal the ideal $I=(x^{a+t},y^{a+b+t},z^{t+1},x^{a}y^{a+b}z)$ in $\F[x,y,z]$ has the weak Lefschetz property for all $t\geq \frac{2a+b+1}{3}$. The same is true when $b=4$ and $t\geq \frac{2a+b+1}{3}$ is even.
\end{cor}

Before giving the proof, we note that Proposition 4.14(i) in \cite{Cook-Nagel-21} says, assuming the conditions in \eqref{conditions} hold, that $I=(x^{t+a_{1}}, y^{t+a_{2}}, z^{t+a_{3}}, x^{a_{1}}y^{a_{2}}z^{a_{3}})$ enjoys WLP whenever $t$ and $a_{1}+a_{2}+a_{3}$ have the same parity. The case we are considering is $a_{1}=a$, $a_{2}=a+b$, and $a_{3}=1$, so the aforementioned proposition says WLP holds when $t$ and $b$ have opposite parities. Our argument recovers this result for $1\leq b\leq 3$; the new contribution of this corollary is settling the cases $b=2,4$ for $t$ even and $b=1,3$ for $t$ odd.
%%%%%%%%%%%%%%%%%%%%%%%%%%%%%%%%%%
%------- CASE b=0 COMMENT -------%
% \textcolor{red}{Do we want to include the case $b=0$? It is already known, but probably won't hurt if it also follows from what we are doing. It would correspond to $L=2K+1$.}
% \textcolor{orange}{Maybe? We could mention (outside the proof) that $b=0$ means WLP fails when $t$ is even (since $2a+1$ is odd, cf. the paragraph after Conjecture~\ref{cook-nagel-conj}) and holds when $t$ is odd (since then $t$ and $2a+1$ have the same parity, \cite{Cook-Nagel-21} Prop 4.14). Most of our results assume $L\leq 2K$; I'm not sure if they remain valid at $L=2K+1$.}
%%%%%%%%%%%%%%%%%%%%%%%%%%%%%%%%%%
%%%%%%%%%%%%%%%%%%%%%%%%%%%%%%%%%%

\begin{proof}
First, let us translate the corollary statement into the language of $K$ and $L$. From \eqref{a3=1-conditions}, we have
\begin{equation*}
    \frac{2a+b+1}{3}=L\quad \text{and}\quad K=\frac{a+2b-1}{3}\quad \implies\quad b=2K-L+1.
\end{equation*}
Thus, $1\leq b\leq 4$ is equivalent to $2K-3\leq L\leq 2K$, and our threshold for $t$-values becomes $t\geq L$. Moreover, Theorem~\ref{roots} shows that all roots of $P^{(\varepsilon)}(t)$, $Q(t)$, and $R^{(\varepsilon)}(t)$ have value at most $L-1$, whence it suffices to prove that $S^{(\varepsilon)}(t)$ has no (integer) roots greater than or equal to $L$ to conclude $\det\big(A^{(\varepsilon)}(t)\big)$ does not vanish for $t\geq L$. By the system constructed from Lemma~\ref{vanishing}, this is equivalent to $I$ enjoying WLP for all such $t$.

We examine the relevant cases one at a time: $L=2K$ (which is $b=1$), $L=2K-1$ (which is $b=2$), $L=2K-2$ (which is $b=3$), and $L=2K-3$ (which is $b=4$).

First, suppose $L=2K$. Since $L$ is even, Observation~\ref{deg-of-S} gives
\begin{equation*}
    \deg\big(S^{(\varepsilon)}(t)\big)=2\left\lfloor\frac{2K-2K+\varepsilon}{2}\right\rfloor=0\quad \text{no matter the choice of}\ \varepsilon.
\end{equation*}
This implies $S^{(\varepsilon)}(t)=1$; in particular, $S^{(\varepsilon)}(t)$ has no roots at all in this case.

Next, suppose $L=2K-1$. (Note that $L\geq K+1$ then forces $K\geq 2$.) Since $L$ is odd, Observation~\ref{deg-of-S} gives
\begin{equation*}
    \deg\big(S^{(1)}(t)\big)=2\left\lfloor\frac{2K-(2K-1)+1}{2}\right\rfloor=2,\quad \text{and therefore}\quad \deg\big(S^{(0)}(t)\big)=0.
\end{equation*}
It follows immediately that $S^{(0)}(t)$ has no roots, so we need only consider $S^{(1)}(t)$. By Lemma~\ref{sum-of-S-roots}, its root sum is
\begin{equation*}
    \alpha=\frac{1}{2}(2K-1)\big((K-1)-K+1-2(1)\big)=-(2K-1).
\end{equation*}
To obtain the constant term, $L=2K-1$ is equivalent to $\delta=K-1$. Hence, using Lemma~\ref{value-of-S(-K)} with $L=2K-1$,
\begin{equation*}
    S^{(1)}(-K)=(-1)^{\frac{1}{2}(2)}\cdot \prod_{\substack{K-1\leq r\leq K-1 \\ r\not\equiv K\, (\text{mod}\,2)}}r\cdot \prod_{\substack{3K-2\leq r\leq 3K-2\\ r\equiv K\, (\text{mod}\,2)}}r=-(K-1)(3K-2).
\end{equation*}
This shows the constant term $\beta$ of $S^{(1)}(t)$ is
\begin{equation*}
    \beta=S^{(1)}(-K)-K^{2}-\alpha K=-(K-1)(3K-2)-K^{2}+(2K-1)K=-2(K-1)^{2}.
\end{equation*}
The upshot of these calculations is
\begin{equation*}
    S^{(1)}(t)=t^{2}+(2K-1)t-2(K-1)^{2}\quad \text{when}\ L=2K-1.
\end{equation*}
Notice that the derivative of $S^{(1)}(t)$ is strictly positive for $t\geq 0$. Therefore, nonvanishing for $t\geq L$ follows from the calculation
\begin{equation*}
    S^{(1)}(L)=(2K-1)^{2}+(2K-1)(2K-1)-2(K-1)^{2}=2K(3K-2)>0.
\end{equation*}

Next, suppose $L=2K-2$. (Note that $L\geq K+1$ then forces $K\geq 3$.) Since $L$ is even, Observation~\ref{deg-of-S} gives
\begin{equation*}
    \deg\big(S^{(\varepsilon)}(t)\big)=2\left\lfloor\frac{2K-(2K-2)+\varepsilon}{2}\right\rfloor=2\quad \text{no matter the choice of}\ \varepsilon.
\end{equation*}
By Lemma~\ref{sum-of-S-roots}, the root sum of $S^{(\varepsilon)}(t)$ is given by
\begin{align*}
    \alpha=\frac{1}{2}(2K-2)((K-2)-K+1-2\varepsilon) & =(K-1)(-1-2\varepsilon) \\
    & =\begin{cases}
        -3(K-1) & \text{if}\ \varepsilon=1, \\
        -(K-1) & \text{if}\ \varepsilon=0.
    \end{cases}
\end{align*}
To obtain the constant term, $L=2K-2$ corresponds to $\delta=K-2$. An appeal to Lemma~\ref{value-of-S(-K)} with $L=2K-2$ shows
\begin{align*}
    S^{(\varepsilon)}(-K) & =(-1)^{{\frac{1}{2}(2)}}\cdot \prod_{\substack{K-2\leq r\leq K-1 \\ r\not\equiv K+1-\varepsilon\, (\text{mod}\, 2)}}r\cdot \prod_{\substack{3K-4\leq r\leq 3K-3 \\ r\equiv K+1-\varepsilon\, (\text{mod}\, 2)}}r \\
    & =\begin{cases}
        -(K-2)(3K-4) & \text{if}\ \varepsilon=1, \\
        -(K-1)(3K-3) & \text{if}\ \varepsilon=0.
    \end{cases}
\end{align*}
The constant term $\beta$ is given by $S^{(\varepsilon)}(-K)-K^{2}+\alpha K$. Omitting the straightforward calculations, we content ourselves with stating for $L=2K-2$ that
\begin{equation*}
    S^{(1)}(t)=t^{2}+3(K-1)t-(K-2)^{2}\quad \text{and}\quad S^{(0)}(t)=t^{2}+(K-1)t-(3K^{2}-8K+6).
\end{equation*}
As in the previous case, the derivative of $S^{(\varepsilon)}(t)$ is strictly positive for $t\geq 0$. It is enough to show then that $S^{(\varepsilon)}(L)>0$, and indeed (since $K\geq 3$)
\begin{align*}
    S^{(1)}(L) & =(2K-2)^{2}+3(K-1)(2K-2)-(K-2)^{2}=10(K-1)^{2}-(K-2)^{2}>0, \\
    S^{(0)}(L) & =(2K-2)^{2}+(K-1)(2K-2)-(3K^{2}-8K+6)=K(3K-4)>0.
\end{align*}

Finally, suppose $L=2K-3$. (Note that $L\geq K+1$ then forces $K\geq 4$.) Since $L$ is odd, Observation~\ref{deg-of-S} gives
\begin{equation*}
    \deg\big(S^{(1)}(t)\big)=2\left\lfloor\frac{2K-(2K-3)+1}{2}\right\rfloor=4,\quad \text{and therefore}\quad \deg\big(S^{(0)}(t)\big)=2.
\end{equation*}
Because $S^{(1)}(t)$ is a quartic, our current tools are insufficient to give a precise description. (We note, however, that WLP is known to hold when $b=4$ and $t\geq L$ is odd from Proposition 4.14(i) in \cite{Cook-Nagel-21}.) So, restricting our attention to $S^{(0)}(t)$, Lemma~\ref{sum-of-S-roots} gives the root sum:
\begin{equation*}
    \alpha=\frac{1}{2}(2K-3)((K-3)-K+1-0)=-(2K-3).
\end{equation*}
To obtain the constant term, $L=2K-3$ corresponds to $\delta=K-3$. According to Lemma~\ref{value-of-S(-K)} with $L=2K-3$,
\begin{equation*}
    S^{(0)}(-K)=(-1)^{\frac{1}{2}(2)}\cdot \prod_{\substack{K-3\leq r\leq K-1 \\ r\not\equiv K+1\, (\text{mod}\,2)}}r\cdot \prod_{\substack{3K-6\leq r\leq 3K-4\\ r\equiv K+1\, (\text{mod}\,2)}}r=-(K-2)(3K-5).
\end{equation*}
This shows the constant term $\beta$ of $S^{(0)}(t)$ is
\begin{equation*}
    \beta=S^{(0)}(-K)-K^{2}-\alpha K=-(K-2)(3K-5)-K^{2}+(2K-3)K=-2(K^{2}-4K+5).
\end{equation*}
The upshot of these calculations is
\begin{equation*}
    S^{(0)}(t)=t^{2}+(2K-3)t-2(K^{2}-4K+5)\quad \text{when}\ L=2K-3.
\end{equation*}
Once more, the derivative of $S^{(0)}(t)$ is strictly positive for $t\geq 0$, whence nonvanishing for $t\geq L$ follows from the calculation below (using $K\geq 4$):
\begin{equation*}
    S^{(0)}(L)=(2K-3)^{2}+(2K-3)(2K-3)-2(K^{2}-4K+5)=2(K-2)(3K-2)>0.
\end{equation*}
\end{proof}

Unfortunately, $L\leq 2K-4$ implies $\deg\big(S^{(\varepsilon)}(t)\big)\geq 4$ no matter the choice of $\varepsilon$. This means we would need to know more coefficients in $\det\big(A^{(\varepsilon)}(t)\big)$ to explicitly describe $S^{(\varepsilon)}(t)$. Although the strategy employed in Lemmas~\ref{top-block} and \ref{bottom-block} could in principle be used to find the coefficient of $t^{L^{2}-\delta-2}$ (i.e. the ``third'' coefficient) in $\det\big(A^{(\varepsilon)}(t)\big)$, the argument becomes more complicated in the sense that there is no longer a unique choice of column indices which achieves the correct $t$-degree.

However, we observed one interesting phenomenon about $S^{(\varepsilon)}(t)$ that might open another route to lower values of $L$ in Corollary~\ref{no-roots-greater-than}: our experiments indicate that when $L$ is even, the involution $t\mapsto -(t+L)$ sends the $S^{(1)}(t)$ to $S^{(0)}(t)$. When $L$ is odd, on the other hand, $S^{(\varepsilon)}(t)$ appears to be invariant under $t\mapsto -(t+L)$. (Equivalently, the roots of $S^{(\varepsilon)}(t)$ come in pairs when $L$ is odd: $\lambda$ and $-(\lambda+L)$.) If one could prove this, it should allow a rewriting of $S^{(\varepsilon)}(t)$ with effectively half as many unknowns.

\vspace{15pt}

\begin{center}
    \textbf{\textit{Acknowledgments}}
\end{center}\vspace{5pt}

We are immensely grateful for the computer algebra system \texttt{Macaulay2} (\cite{Grayson-Stillman}) and the Online Encyclopedia of Integer Sequences (\cite{OEIS}) for their assistance in experimentation and the detection of general patterns in our experimental data, respectively. For transparency, we also wish to appropriately credit ChatGPT and Copilot for helpful suggestions and references for some of our determinant calculations. (However, everything in this document was written by the authors; no content was copied-and-pasted from either artificial intelligence platform.)

\appto{\bibsetup}{\raggedright}
\printbibliography

@article{Booth-Vraciu,
    author = {Booth, Matthew Davidson and Vraciu, Adela},
    title = {The generators of a colon ideal with an application to the weak Lefschetz property for monomial almost complete intersections in three variables},
    journal = {Experimental Mathematics},
    pages = {1--44},
    year = {2026},
    publisher = {Taylor \& Francis},
    doi = {10.1080/10586458.2026.2709599},
}

@article{Cook-Nagel-21,
    author = {Cook, II, David and Nagel, Uwe},
    title = {Syzygy bundles and the weak Lefschetz property of monomial almost complete intersections},
    volume = {13},
    journal = {Journal of Commutative Algebra},
    number = {2},
    publisher = {Rocky Mountain Mathematics Consortium},
    pages = {157 -- 178},
    year = {2021},
    doi = {10.1216/jca.2021.13.157}
}

@misc{Grayson-Stillman,
    author = {Grayson, Daniel R. and Stillman, Michael E.},
    title = {Macaulay2, a Software System for Research in Algebraic Geometry},
    howpublished = {Available at \url{http://www2.macaulay2.com}}
}

@article{Krattenthaler-99,
    author  = {Krattenthaler, Christian},
    title   = {Advanced Determinant Calculus},
    journal = {S{\'e}minaire Lotharingien de Combinatoire},
    volume  = {42},
    year    = {1999},
    pages   = {Article B42q},
    note    = {The Andrews Festschrift, 67 pp.}
}

@article{Mig-Mir-Nag-11,
    author = {Juan C. Migliore and Rosa M. Mir{\'o}-Roig and Uwe Nagel},
    title = {Monomial Ideals, Almost Complete Intersections, and the Weak Lefschetz Property},
    journal = {Transactions of the American Mathematical Society},
    number = {1},
    pages = {229--257},
    publisher = {American Mathematical Society},
    volume = {363},
    year = {2011},
    URL = {http://www.jstor.org/stable/40997329}
}

@misc{OEIS,
  author = {{OEIS Foundation Inc.}},
  title = {The {O}n-{L}ine {E}ncyclopedia of {I}nteger {S}equences},
  year = {2026},
  howpublished = {\url{https://oeis.org}},
}

@article{Stanley-80,
    author = {Stanley, Richard P.},
    title = {Weyl Groups, the Hard Lefschetz Theorem, and the Sperner Property},
    journal = {SIAM Journal on Algebraic Discrete Methods},
    volume = {1},
    number = {2},
    pages = {168-184},
    year = {1980},
    doi = {10.1137/0601021},
    eprint = {https://doi.org/10.1137/0601021}
}

\end{document}